\documentclass[oneside,english]{amsart}
\usepackage[T1]{fontenc}
\usepackage[latin9]{inputenc}
\usepackage{mathrsfs}
\usepackage{amstext}
\usepackage{amsthm}
\usepackage{amssymb}
\usepackage{amsmath}
\usepackage[all]{xy}

\makeatletter

\newcommand{\lyxmathsym}[1]{\ifmmode\begingroup\def\b@ld{bold}
  \text{\ifx\math@version\b@ld\bfseries\fi#1}\endgroup\else#1\fi}

\numberwithin{equation}{section}
\numberwithin{figure}{section}

\makeatother

\theoremstyle{plain}
\newtheorem{thm}{\protect\theoremname}
\newtheorem{prop}[thm]{\protect\propositionname}
\newtheorem{lem}[thm]{\protect\lemmaname}
\theoremstyle{remark}
\newtheorem{rem}[thm]{\protect\remarkname}
\theoremstyle{plain}
\newtheorem{cor}[thm]{\protect\corollaryname}
\theoremstyle{definition}
\newtheorem{example}[thm]{\protect\examplename}
\usepackage{babel}
\providecommand{\corollaryname}{Corollary}
\providecommand{\examplename}{Example}
\providecommand{\lemmaname}{Lemma}
\providecommand{\propositionname}{Proposition}
\providecommand{\remarkname}{Remark}
\providecommand{\theoremname}{Theorem}

\begin{document}
\global\long\def\G{\mathcal{G}}%
 
\global\long\def\F{\mathcal{F}}%
 
\global\long\def\H{\mathcal{H}}%
\global\long\def\Z{\mathcal{Z}}%
 
\global\long\def\L{\mathcal{L}}%
\global\long\def\U{\mathcal{U}}%
\global\long\def\W{\mathcal{W}}%
 
\global\long\def\E{\mathcal{E}}%
\global\long\def\B{\mathcal{B}}%
 
\global\long\def\A{\mathcal{A}}%
\global\long\def\D{\mathcal{D}}%
\global\long\def\O{\mathcal{O}}%
 
\global\long\def\N{\mathcal{N}}%
 
\global\long\def\X{\mathcal{X}}%
 
\global\long\def\lm{\operatorname{lim}\nolimits}%
 
\global\long\def\then{\Longrightarrow}%

\global\long\def\V{\mathcal{V}}%
\global\long\def\C{\mathcal{C}}%
\global\long\def\adh{\operatorname{adh}}%
\global\long\def\Seq{\operatorname{Seq}}%
\global\long\def\intr{\operatorname{int}}%
\global\long\def\cl{\operatorname{cl}}%
\global\long\def\inh{\operatorname{inh}}%
\global\long\def\diam{\operatorname{diam}\ }%
\global\long\def\card{\operatorname{card}}%
\global\long\def\T{\operatorname{T}}%
\global\long\def\S{\operatorname{S}}%
\global\long\def\id{\operatorname{id}}%

\global\long\def\DD{\mathfrak{D}}%

\global\long\def\pt{\operatorname{pt}}%
\global\long\def\FF{\mathfrak{F}}%
\global\long\def\UU{\mathfrak{U}}%
\global\long\def\GG{\mathfrak{G}}%

\global\long\def\sel{\mathcal{S}}%

\global\long\def\cont{\mathscr{C}}%
\global\long\def\betaO{\beta_{\O_{\xi}}}%
\global\long\def\betaC{\beta_{\C_{\xi}}}%

\global\long\def\Conv{\mathsf{Conv}}%

\begin{abstract}
We extend the classical Stone topology on the set $\mathbb{U}X$ of
ultrafilters over a set $X$ to a compact topology $\beta$ on the
set $\mathbb{F}X$ of all filters on $X$, and, given a convergence
structure $\xi$ on $X$, we study the companion (pre)convergences
$(\alpha_{\xi})_{*}$, $\alpha_{\xi}=\beta\wedge(\alpha_{\xi})_{*}$,
and $\hat{\xi}$ on $\mathbb{F}X$. We show that these constructions
extend the filter functor $\mathbb{F}:\mathsf{Set}\to\mathsf{Set}$
and its subfunctors to endofunctors on the category of preconvergence
spaces, and we analyze how depth properties (such as finite depth,
pseudotopological, and pretopological character) as well as openness,
closedness, and compactness lift to spaces of filters. This unified
framework recovers the Stone topology on $\mathbb{U}X$, the space
of points of a convergence lattice on the subspace $\mathbb{U}_{i}X_{\xi}$
of irreducible ultrafilters, and the upper Vietoris topology (along
with natural hyperspace preconvergences) on the set $\mathbb{P}X\setminus\{\emptyset\}$
of non-empty subsets of $X$ when identified with the subspace $\mathbb{F}_{0}X$
of principal filters. Finally, denoting by $\mathbb{F}_{\xi}X$ the
set of $\xi$-convergent filters on a convergence space $(X,\xi)$
, we establish a duality between filter-selections $\mathcal{S}:X\to\mathbb{F}_{\xi}X$
and centered limit-selections $\ell:\mathbb{F}_{\xi}X\to X$: diagonality
and strong diagonality of $\xi$ are characterized via the continuity
of filter-selections into $(\mathbb{F}_{\xi}X,\hat{\xi})$, $(\mathbb{F}_{\xi}X,\beta)$,
and $(\mathbb{F}_{\xi}X,\alpha_{\xi})$, whereas selective regularity
and $\xi_{\ell}$-regularity of $\xi$ are characterized dually via
the continuity of centered limit-selections $\ell$ out of these filter
spaces.
\end{abstract}

\address{$^{\dagger}$Department of Mathematics, Kean University, Jersey City
campus, 2039 Kennedy Blvd, Jersey City, NJ 07305}
\address{$^{*}$Department of Mathematics, Faculty of Science, Ankara University,
06100, Ankara, TÜRK\.{I}YE}
\email{$^{\dagger}$fmynard@kean.edu}
\email{$^{*}$oguzhankplann@gmail.com}
\title{spaces of filters, regularity, and diagonality}
\author{O\u{g}uzhan Kaplan$^{*}$ and Frédéric Mynard$^{\dagger}$}
\maketitle

\section{Introduction}

Convergence spaces, as introduced in Choquet's foundational work \cite{cho},
are defined in terms of convergence of filters, as formally introduced
by Cartan \cite{cartan1937,cartan1937b}. The theory was further developed
among others by Kowalsky \cite{kowalsky}, Fischer \cite{Fischer},
Kent and Richardson (e.g., \cite{kent.quo,frivc1992regularity,Kent72,KentRichcomp,KFseq,KMRS,KR.cembeddedKbutnotT,KR.decompositionseries,KR.diag,KR.loccomp}),
Binz \cite{Binz}, and more recently by Dolecki and his collaborators
(e.g., \cite{DM.book,royalRoad} and references therein). It provides
a natural categorical extension of general topology in which convergence
of filters, rather than open sets, serves as the primitive object,
and finds extensive applications in Functional Analysis (e.g., \cite{BB.book,nel2016continuity}
and references therein) and in Topology (e.g., \cite{DM.book,royalRoad}
and references therein).

The set $\mathbb{U}X$ of all ultrafilters over a given set $X$,
endowed with its usual Stone topology $\beta$, finds applications
in general and pointfree topology, e.g., \cite{MR698074}, topological
dynamics, e.g., \cite{Blass}, Ramsey Theory, e.g., \cite{HS}, and
more. On the other hand, some non-topological convergence properties
of a convergence space $(X,\xi)$ find topological interpretations
in $(\mathbb{U}X,\beta)$ \cite{myn.completeness,MYNARD2020107233}. 

In this paper, we extend $\beta$ to a compact topology on the set
$\mathbb{F}X$ of all (proper) filters on $X$. Given a convergence
structure $\xi$ on $X$, we then introduce and study three companion
(pre)convergences on $\mathbb{F}X$: the preconvergence $(\alpha_{\xi})_{*}$,
its infimum $\alpha_{\xi}=\beta\wedge(\alpha_{\xi})_{*}$ with the
compact topology $\beta$, and the preconvergence $\hat{\xi}$.

This unified framework brings together several seemingly distinct
constructions as subspaces of $\mathbb{F}X$. For instance:
\begin{itemize}
\item On $\mathbb{U}X$, the topology $\beta$ recovers the classical compact
Hausdorff, zero-dimensional Stone space.
\item On the subspace $\mathbb{U}_{i}X_{\xi}$ of irreducible ultrafilters
\cite{hoffmann1977irreducible}, the convergence $\alpha_{\xi}$ coincides
with $(\alpha_{\xi})_{*}$ and recovers the space of points of $(X,\xi)$
viewed as a convergence lattice \cite{FredetJean,MYNARD2022108226}.
\item On the subspace $\mathbb{F}_{0}X$ of principal filters--identified
with the set $\mathbb{P}X\setminus\{\emptyset\}$ of non-empty subsets
of $X$-- the topology $\beta$ induces the lower topology, the
open-set variant $\beta_{\mathcal{O}_{\xi}}$ induces the upper Vietoris
topology, and $(\alpha_{\xi})_{*}$ yields a natural hyperspace preconvergence
that preserves pseudotopological and pretopological character.
\end{itemize}
In the context of convergence spaces, topologicity and regularity
are two fundamental dual properties (consider, e.g., \cite[Theorems VI.2.19 and VI.3.18]{DM.book})
and both notions together with some weaker forms such as diagonality
and weak regularity have been extensively studied, e.g., \cite{KR.diag,dolecki2009weak,Cochran75,cook,frivc1992regularity,KR.preg,KR.regseries2,KR.regularityseries},
but not characterized through $(\mathbb{U}X,\beta)$. We address this
gap in Section \ref{sec:Continuity-of-selections} via continuity
of selections. Indeed, the main payoff of these spaces of filters
emerges when considering our convergences in restriction to the space
$\mathbb{F}_{\xi}X$ of $\xi$-convergent filters in order to consider
continuity of \emph{selections }$\sel:X\to\mathbb{F}_{\xi}X$, selecting
for each $x\in X$ a filter $\sel(x)$ $\xi$-converging to $x$,
as well as of \emph{limit-selections }$\ell:\mathbb{F}_{\xi}X\to X$
selecting for each convergent filter $\F$ one of its limit points
$\ell(\F)$. 

It turns out that diagonality and strong diagonality of $\xi$ can
be characterized via the continuity of filter-selections into $(\mathbb{F}_{\xi}X,\beta)$,
$(\mathbb{F}_{\xi}X,\alpha_{\xi})$, and $(\mathbb{F}_{\xi}X,\hat{\xi})$,
while variants of regularity parametrized by a limit-selection $\ell$
are characterized via the continuity of $\ell$ out of $(\mathbb{F}_{\xi}X,\beta)$,
$(\mathbb{F}_{\xi}X,\alpha_{\xi})$, and $(\mathbb{F}_{\xi}X,\hat{\xi})$.

The paper is organized as follows. Section \ref{sec:On-filters-and}
collects the necessary preliminaries on filters, grills, and contours,
and Section \ref{sec:Preconvergence-and-convergence} reviews preconvergence
and convergence structures together with the separation properties
(in particular, f-reciprocity and dual pretopologies induced by the
convergence of principal ultrafilters) used later. In Section \ref{sec:Space-of-(ultra)filtersSET},
we construct the compact topology $\beta$ on $\mathbb{F}X$ and show
that a subfunctor $\mathbb{D}$ of the filter functor $\mathbb{F}$
lifts to a functor $\mathbb{D}_{\beta}\colon\mathsf{Set}\to\mathsf{Top}$. 

Section \ref{sec:Spaces-of-(ultra)filtersCONV} introduces the preconvergences
on spaces of filters alluded to above, identifies the role of irreducible
filters and Noetherian spaces, and investigates how these constructions
lift subfunctors of the filter functor $\mathbb{F}$ to endofunctors
of the category $\mathsf{Conv}_{*}$ of preconvergence spaces and
interact with depth properties (finite depth, pseudotopological, and
pretopological character), with counterexamples showing where the
Hausdorff assumption is essential. Section \ref{sec:-Open--closed--and}
examines when special subsets of our spaces of filters are open, closed,
and compactness in terms of property for a corresponding subspace
of $(X,\xi)$, and introduces the companion topologies $\beta_{\mathcal{O}_{\xi}}$
and $\beta_{\mathcal{C}_{\xi}}$. Section \ref{sec:On--and} specializes
the framework to the set $\mathbb{F}_{0}X$ of principal filters,
identified with the set of non-empty subsets of $X$. Finally, Section
\ref{sec:Continuity-of-selections} develops the duality between filter-selections
and centered limit-selections, establishing the continuity characterizations
of diagonality and selective regularity along with examples separating
the various notions. 

\section{\label{sec:On-filters-and}On filters and grills}

Let $\mathbb{P}X$ denote the power set of $X$, and let $\mathbb{F}X$
and $\mathbb{U}X$ denote the sets of all (set-theoretic) proper filters
on $X$ and of all ultrafilters on $X$ respectively. Many elements
in this section and the construction in Section \ref{sec:Space-of-(ultra)filtersSET}
are classical when restricted to $\mathbb{U}X$, but not as well known
on $\mathbb{F}X$. This is why some proofs are included, to check
that what is expected to go through actually does, and to spell out
explicitly the slight differences with the classical construction
on $\mathbb{U}X$, which is recovered by restriction.

If $\A,\B\subset\mathbb{P}X$, we say that $\A$ and $\B$ \emph{mesh},
in symbols, $\A\#\B$, if $A\cap B\neq\emptyset$ whenever $A\in\A$
and $B\in\B$ and $\A$ \emph{is finer than }$\B$, or $\B$ \emph{is
coarser than $\A$}, in symbols $\A\geq\B$ if for every $B\in\B$
there is $A\in\A$ with $A\subset B$. Given a set $\F$ of subsets
of $X$, its \emph{grill }$\F^{\#}$ is the collection of sets meshing
with $\F$, that is,
\[
\F^{\#}=\left\{ A\subset X:\{A\}\#\F\right\} ,
\]
while its \emph{isotone hull }$\F^{\uparrow}$ is given by 
\[
\F^{\uparrow}=\left\{ A\subset X:\exists F\in\F\left(F\subset A\right)\right\} .
\]
A set $\F$ of subsets of $X$ is called \emph{isotone }if $\F=\F^{\uparrow}$.
Note that 
\[
\F\subset\F^{\#\#}=\F^{\uparrow},
\]
and 
\begin{equation}
A\notin\F\iff X\setminus A\in\F^{\#}\label{eq:grilldual}
\end{equation}
 for any isotone family $\F$ of subsets of $X$. Note also that
\begin{equation}
\F\in\mathbb{U}X\iff\F=\F^{\#}\label{eq:ultragrill}
\end{equation}
for every $\F\in\mathbb{F}X$. 

Let $\A\subset\mathbb{P}X$, $\B\subset\mathbb{P}Y$ and $R\subset X\times Y$.
As usual, if $x\in X$, $y\in Y$ then $R(x)=\{t\in Y:(x,t)\in R\}$
and $R^{-}(y)=\{s\in X:(s,y)\in R\}$ and if $A\subset X$ and $B\subset Y$
then $R(A)=\bigcup_{x\in A}R(x)$ and $R^{-}(B)=\bigcup_{y\in B}R^{-}(y)$
while $R[\A]=\{R(A):A\in\A\}$ and $R^{-}[\B]=\{R^{-}(B):B\in\B\}$.
Note that 
\begin{equation}
R\in(\A\times\B)^{\#}\iff R[\A]\#\B\iff R^{-}[\B]\#\A.\label{eq:meshproductrelation}
\end{equation}

In particular, if $f:X\to Y$ and $\F\in\mathbb{F}X$ then $f[\F]$
is a filter-base on $Y$ and the corresponding filter 
\[
f[\F]^{\uparrow}=\{B\subset Y:f^{-}(B)\in\F\}
\]
is the \emph{image filter} of $\F$ under $f$. Note that $f[\U]^{\uparrow}\in\mathbb{U}Y$
whenever $\U\in\mathbb{U}X$. 

Given a subset $A$ of $X$, let 
\[
\alpha(A)=\{\F\in\mathbb{F}X:A\in\F\},
\]
\[
\gamma(A)=\{\F\in\mathbb{F}X:A\in\F^{\#}\}.
\]

Note that 
\begin{equation}
\alpha(A\cap B)=\alpha(A)\cap\alpha(B)\label{eq:alphaofintersection}
\end{equation}
 and 
\begin{equation}
\gamma(A\cup B)=\gamma(A)\cup\gamma(B).\label{eq:gammaunion}
\end{equation}

Moreover, 
\begin{equation}
A\subset B\iff\alpha(A)\subset\alpha(B)\iff\gamma(A)\subset\gamma(B).\label{eq:inclusionalphagamma}
\end{equation}

In view of (\ref{eq:grilldual}), 
\begin{equation}
\mathbb{F}X\setminus\alpha(A)=\gamma(X\setminus A),\label{eq:complalpha}
\end{equation}
and, in view of (\ref{eq:ultragrill}),
\begin{equation}
\beta(A):=\alpha(A)\cap\mathbb{U}X=\gamma(A)\cap\mathbb{U}X,\label{eq:beta}
\end{equation}
and, combining with (\ref{eq:complalpha}),
\begin{equation}
\mathbb{U}X\setminus\beta A=\beta(X\setminus A).\label{eq:Ucompl}
\end{equation}

Note that if $\H\in\mathbb{F}X$ then $\alpha[\H]^{\uparrow}$ and
$\gamma[\H]^{\uparrow}$ are filters on $\mathbb{F}X$ with $\gamma[\H]^{\uparrow}\leq\alpha[\H]^{\uparrow}$.
Moreover,
\begin{equation}
\mathbb{D}\in\alpha[\H]^{\#}\iff\H\subset\bigcup_{\D\in\mathbb{D}}\D\label{eq:grillalpha}
\end{equation}
and 
\begin{equation}
\mathbb{D}\in\gamma[\H]^{\#}\iff\H\subset\bigcup_{\D\in\mathbb{D}}\D^{\#}.\label{eq:grillgamma}
\end{equation}

Given $\mathfrak{F}\in\mathbb{F}(\mathbb{F}X)$, its \emph{contour
}
\begin{equation}
\int\mathfrak{F}=\bigcup_{\mathbb{D}\in\mathfrak{F}}\bigcap_{\D\in\mathbb{D}}\D\label{eq:contourdef}
\end{equation}
 is a filter on $X$ and satisfies 
\begin{equation}
A\in\int\mathfrak{F}\iff\alpha(A)\in\mathfrak{F}\label{eq:contouralpha}
\end{equation}
and 
\begin{equation}
A\in\left(\int\FF\right)^{\#}\iff\gamma(A)\in\FF^{\#}.\label{eq:grillcontour}
\end{equation}
 Hence, in view of (\ref{eq:ultragrill}) and (\ref{eq:beta}),
\begin{equation}
\FF\in\mathbb{UU}X\then\int\FF\in\mathbb{U}X.\label{eq:contourultra}
\end{equation}

We extend the notation of (\ref{eq:beta}) to filters: $\beta(\F)=\{\U\in\mathbb{U}X:\U\geq\F\}$
whenever $\F\in\mathbb{F}X$. 
\begin{prop}
\label{prop:betaofcontour} If $\FF\in\mathbb{FF}X$ then
\[
\beta\Big(\int\FF\Big)=\bigcup_{\UU\in\beta\FF}\beta(\int\UU).
\]
Hence, if $\FF\in\mathbb{FU}X$ then
\[
\beta\Big(\int\FF\Big)=\Big\{\int\UU:\UU\in\beta\FF\Big\}.
\]
\end{prop}

\begin{proof}
If $\U\in\beta(\int\FF)$ but $\U\ngeq\int\UU$ for every $\UU\in\beta\FF$,
then there is $U_{\UU}\in\int\UU$ with $U_{\UU}\notin\U$, equivalently,
$X\setminus U_{\UU}\in\U$ and $\alpha(U_{\UU})\in\UU$. There is
a finite subset $\DD$ of $\beta\FF$ with $\bigcup_{\UU\in\DD}\alpha(U_{\UU})\in\FF$.
As $\bigcup_{\UU\in\DD}\alpha(U_{\UU})\subset\alpha(\bigcup_{\UU\in\DD}U_{\UU})$,
we have $\alpha(\bigcup_{\UU\in\DD}U_{\UU})\in\FF$, equivalently,
$\bigcup_{\UU\in\DD}U_{\UU}\in\int\FF$ and $\bigcup_{\UU\in\DD}U_{\UU}\notin\U$,
which is a contradiction. Hence $\U\geq\int\UU$ for some $\UU\in\beta\FF$.
Conversely, if $\U\in\beta(\int\UU)$ for some $\UU\in\beta\FF$ then
$\U\geq\int\UU\geq\int\FF$ and $\U\in\beta(\int\FF)$.

Moreover, if $\FF\in\mathbb{FU}X$ then $\beta(\int\UU)=\{\int\UU\}$
by (\ref{eq:contourultra}) which yields the second formula.
\end{proof}

Let 
\begin{eqnarray}
h:X & \to & \mathbb{U}X\label{eq:identifyxtoxpt}\\
x & \mapsto & \{x\}^{\uparrow}.\nonumber 
\end{eqnarray}
 This is a one-to-one map and thus we may identify its image $h(X)$
with $X$, thus seeing $X$ as a subset of $\mathbb{U}X$ or of the
larger set $\mathbb{F}X$. 
\begin{lem}
\label{lem:trivialcontours} If $\F\in\mathbb{F}X$, $\FF,\mathfrak{G}\in\mathbb{FF}X$
and $\mathbb{\mathbb{D}\subset\mathbb{FF}}X$ then 
\begin{enumerate}
\item 
\[
\int\{\F\}^{\uparrow_{\mathbb{F}X}}=\int h[\F]=\int\alpha[\F]^{\uparrow}=\F;
\]
\item 
\[
\FF\leq\mathfrak{G}\then\int\FF\leq\int\mathfrak{G};
\]
\item 
\[
\int\bigcap_{\mathfrak{D}\in\mathbb{D}}\mathfrak{D}=\bigcap_{\mathfrak{D}\in\mathbb{D}}\int\mathfrak{D};
\]
\item 
\[
\int\FF=\int\alpha[\int\FF];
\]
\end{enumerate}
\end{lem}

\begin{rem}
\label{rem:allfiltersarecontoursofultra} Note that as $h:X\to\mathbb{U}X$
takes its values in $\mathbb{U}X$, (1) ensures that for every $\F\in\mathbb{F}X$,
there is $\FF\in\mathbb{F}(\mathbb{U}X)$ with $\int\FF=\F$.
\end{rem}

\begin{proof}
To see (1), note that $A\in\int\{\F\}^{\uparrow}$ if and only if
$\alpha A\in\{\F\}^{\uparrow}$, that is, $\F\in\alpha A$, equivalently,
$A\in\F$.

On the other hand, $A\in\int h[\F]$ if and only if $\alpha A\in h[\F]$,
that is, if and only if there is $F\in\F$ with $h(F)\subset\alpha A$.
Moreover, $h(F)\subset\alpha A$ means that $\{x\}^{\uparrow}\in\alpha A$,
equivalently $x\in A$, for every $x\in F$. Hence, $A\in\int h[\F]$
if and only if there is $F\in\F$ with $F\subset A$, that is, if
and only if $A\in\F$.

Finally, $A\in\int\alpha[\F]^{\uparrow}$ if and only if $\alpha(A)\in\alpha[\F]^{\uparrow}$,
that is, there is $F\in\F$ with $\alpha(F)\subset\alpha(A)$, equivalently,
$F\subset A$. hence $A\in\int\alpha[\F]^{\uparrow}$ if and only
if $A\in\F$. 

(2) Assume $\FF\leq\mathfrak{G}$ and let $A\in\int\FF$. Then $\alpha A\in\FF\subset\mathfrak{G}$
and thus $A\in\int\mathfrak{G}$.

(3) $A\in\int\bigcap_{\mathfrak{D}\in\mathbb{D}}\mathfrak{D}$ if
and only if $\alpha A\in\bigcap_{\mathfrak{D}\in\mathbb{D}}\mathfrak{D}$,
that is, if and only if $\alpha A\in\mathfrak{D}$ for every $\mathfrak{D}\in\mathbb{D}$,
equivalently, $A\in\int\mathfrak{D}$ for every $\mathfrak{D}\in\mathbb{D}$,
that is, $A\in\bigcap_{\mathfrak{D}\in\mathbb{D}}\int\mathfrak{D}$.

(4) follows from (\ref{eq:contouralpha}). 
\end{proof}

\section{\label{sec:Preconvergence-and-convergence}Preconvergence and convergence
structures}

A \emph{preconvergence }$\xi$ on a set $X$ is a relation between
$X$ and $\mathbb{F}X$, denoted by $x\in\lim_{\xi}\F$ if $(x,\F)\in\xi$,
that is monotone in the sense that

\begin{equation}
\tag{monotone } \F\leq\G\then\lm_{\xi}\F\subset\lm_{\xi}\G,\label{eq:monotonelim}
\end{equation}
for every pair of filters $\F$ and $\G$ on $X$. The pair $(X,\xi)$
is a \emph{preconvergence space}. If it is additionally \emph{centered
}in the sense that 
\begin{equation}
\tag{centered } x\in\lm_{\xi}\{x\}^{\uparrow}\label{eq:ptaxiom}
\end{equation}
 for all $x\in X$, then $\xi$ is called a \emph{convergence }and
the pair $(X,\xi)$ is a \emph{convergence space}. A (pre)convergence
space is a \emph{Kent space }if

\begin{equation}
\tag{Kent }x\in\lm_{\xi}\F\then x\in\lm_{\xi}\F\wedge\{x\}^{\uparrow},\label{eq:Kent}
\end{equation}
for every $\F\in\mathbb{F}X$ and $x\in X$ and \emph{of finite depth
}if
\begin{equation}
\tag{finite depth }\lm_{\xi}(\F\cap\G)=\lm_{\xi}\F\cap\lm_{\xi}\G,\label{eq:finitedepth}
\end{equation}
for every pair of filters $\F$ and $\G$ on $X$ and a \emph{pretopological
space }if this is strengthened to 
\begin{equation}
\tag{pretopology }\lm_{\xi}(\bigcap_{\D\in\mathbb{D}}\D)=\bigcap_{\D\in\mathbb{D}}\lm_{\xi}\D,\label{eq:pretopology}
\end{equation}
for every set $\mathbb{D}$ of filters on $X$. 

The \emph{vicinity filter }$\V_{\xi}(x)$ of a point $x$ of a convergence
space $(X,\xi)$ is given by
\[
\V_{\xi}(x)=\bigcap_{x\in\lm_{\xi}\F}\F.
\]
It is easily seen that $(X,\xi)$ is pretopological if and only if
$x\in\lm_{\xi}\V_{\xi}(x)$ for every $x\in X$.

Every topological space $(X,\tau)$ determines a pretopological convergence
$\xi_{\tau}$ via 
\[
x\in\lm_{\xi_{\tau}}\F\iff\F\geq\N_{\tau}(x),
\]
where $\N_{\tau}(x)=\{V\subset X:\exists O\in\tau,x\in O\subset V\}$
is the neighborhood filter of $x$ in $\tau$. In turn, $\xi_{\tau}$
completely determines $\tau$ so that we identify topologies with
particular pretopologies, hence particular convergences and from now
on, we do not distinguish notationally between a topology and its
presentation as a convergence.

A subset $C$ of a (pre)convergence space $(X,\xi)$ is $\xi$-\emph{closed
}if 
\[
C\in\F\then\lm_{\xi}\F\subset C
\]
for every $\F\in\mathbb{F}X$, and $\xi$-\emph{open} if 
\[
\lm_{\xi}\F\cap C\neq\emptyset\then C\in\F
\]
for every $\F\in\mathbb{F}X$. Let $\O_{\xi}$ denote the set of $\xi$-open
subsets of $X$ and $\O_{\xi}(x)$ the set of open subsets that have
$x$ as an element; let $\C_{\xi}$ denote the set of $\xi$-closed
subsets of $X$. The collection $\O_{\xi}$ is a topology on $X$,
which we call \emph{topological modification of $\xi$ }and denote
$\T\xi$ when thought of as a convergence. It is plain that a convergence
$\xi$ is topological if and only if $x\in\lm_{\xi}\N_{\xi}(x)$ for
every $x\in X$, where the \emph{neighborhood filter of $x$ }is given
by \emph{$\N_{\xi}(x):=\O_{\xi}(x)^{\uparrow}$, }if and only if $\xi$
is pretopological and $\V_{\xi}(x)=\N_{\xi}(x)$ for all $x\in X$.\emph{ }

If $(X,\xi)$ is a (pre)convergence space, a map $\sel:X\to\mathbb{F}X$
with $x\in\lm_{\xi}\sel(x)$ is called a $\xi$-\emph{selection}.
A (pre)convergence is called \emph{diagonal }if $x\in\lm_{\xi}\int\sel[\F]$
whenever $\sel(\cdot)$ is a $\xi$-selection and $x\in\lm_{\xi}\F$.
Topologies are diagonal but there are non-topological diagonal convergences,
though not pretopological.

A function $f:X\to Y$ between two (pre)convergence spaces $(X,\xi)$
and $(Y,\sigma)$ is \emph{continuous}, in symbols $f\in\cont(\xi,\sigma)$,
if 
\[
f(\lm_{\xi}\F)\subset\lm_{\sigma}f[\F]^{\uparrow}
\]
for every filter $\F\in\mathbb{F}X$. Note that the full concrete
subcategories $\mathsf{PreTop}$ and $\mathsf{PsTop}$ of the category
$\mathsf{Conv}$ of convergence spaces and continuous maps are reflective,
with (concrete) reflectors given by $\S_{0}$ and $\S$ respectively,
defined by
\[
x\in\lm_{\S_{0}\xi}\F\iff\F\geq\V_{\xi}(x)
\]
and 
\[
\lm_{\S\xi}\F=\bigcap_{\U\in\beta(\F)}\lm_{\xi}\U,
\]
respectively.

We will denote by $\mathbb{F}_{\xi}X$ and $\mathbb{U}_{\xi}X$ the
set of \emph{$\xi$-convergent} filters, respectively ultrafilters,
on $X$. A convergence space $(X,\xi)$ is \emph{compact }if $\mathbb{U}X=\mathbb{U}_{\xi}X$,
that is, if every ultrafilter converges.

\subsection{Separation properties}

A convergence is \emph{Hausdorff} or $T_{2}$ if limit sets have at
most one element, $T_{1}$ if singletons are closed, and $T_{0}$
if convergence distinguishes points, that is, if
\begin{equation}
\tag{\ensuremath{T_{0}}}y\neq x\then\{\F\in\mathbb{F}X:y\in\lm\F\}\neq\{\F\in\mathbb{F}X:x\in\lim\F\}.\label{eq:T0}
\end{equation}

Let us also consider the separation axiom
\begin{equation}
\tag{\ensuremath{S_{0}}}x\in\lm\F\text{ and }y\in\lm\{x\}^{\uparrow}\then y\in\lm\F,\label{eq:S0separation}
\end{equation}
for every pair of points $x,y$ and every filter $\F$. Every diagonal
convergence, in particular every topology, is $S_{0}$ (\footnote{Consider the selection $\sel(t)=\{t\}^{\uparrow}$ for every $t\neq x$
and $\sel(x)=\F$. Then
\[
y\in\lm\int\sel[\{x\}^{\uparrow}]=\lim\sel(x)=\lim\F
\]
by diagonality.}). Note that if $X$ is $T_{0}$ and $S_{0}$ then ( See , e.g., \cite[Lemma 7(2)]{MYNARD2022108226}):
\begin{equation}
\{x,y\}\subset\lim\{x\}^{\uparrow}\cap\lim\{y\}^{\uparrow}\then x=y.\label{eq:xisy}
\end{equation}

A convergence space on $X$ is \emph{reciprocal }if 
\[
x\in\lm\{y\}^{\uparrow}\then y\in\lm\{x\}^{\uparrow},
\]
for all $x,y\in X$ and \emph{f-reciprocal }if 
\[
\lm\F\cap\lm\H\neq\emptyset\then\lim\F=\lim\H,
\]
for every $\F,\H\in\mathbb{F}X$.

Clearly, a $T_{1}$ convergence is reciprocal and a Hausdorff convergence
is f-reciprocal. Note also that an f-reciprocal space is $S_{0}$
and thus a $T_{0}$ and f-reciprocal space satisfies (\ref{eq:xisy}).
Thus:
\begin{prop}
\label{prop:HisT0andfrec} A convergence is Hausdorff if and only
if it is $T_{0}$ and f-reciprocal.
\end{prop}

\begin{proof}
Assume that the convergence is $T_{0}$ and f-reciprocal. If $\{x,y\}\subset\lim\F$
then $\lim\{x\}^{\uparrow}=\lim\{y\}^{\uparrow}=\lim\F$ by f-reciprocity,
hence $\{x,y\}\subset\lim\{x\}^{\uparrow}\cap\lim\{y\}^{\uparrow}$
and thus $x=y$ by (\ref{eq:xisy}). Hence, the convergence is Hausdorff.
\end{proof}

It is clear that an f-reciprocal space is reciprocal, though the converse
is not true: any $T_{1}$ non-$T_{2}$ topology (say, the cofinite
topology of an infinite set) is reciprocal and $T_{0}$, but not f-reciprocal,
for otherwise it would be Hausdorff. Given a convergence space $(X,\xi)$
consider on $X$ the two dual pretopologies $\xi^{*}$ and $\xi^{\bullet}$
given by the principal adherences
\[
\adh_{\xi^{*}}A=\{x:\lm_{\xi}\{x\}^{\uparrow}\cap A\neq\emptyset\}
\]
and 
\[
\adh_{\xi^{\bullet}}A=\bigcup_{t\in A}\lm_{\xi}\{t\}^{\uparrow}.
\]
They are dual in the sense that 
\[
B\cap\adh_{\xi^{\bullet}}A\neq\emptyset\iff\adh_{\xi^{*}}B\cap A\neq\emptyset,
\]
so that $\V_{\xi^{\bullet}}(B)=\{\adh_{\xi^{*}}B\}^{\uparrow}$ and
$\V_{\xi^{*}}(B)=\{\adh_{\xi^{\bullet}}B\}^{\uparrow}$. Therefore,
$\xi^{\bullet}$-closed and $\xi^{*}$-open are equivalent (\footnote{If $A$ is $\xi^{\bullet}$-closed and 
\[
t\in\lm_{\xi^{*}}\F\cap A=\bigcap_{H\in\F^{\#}}\adh_{\xi^{*}}H\cap A
\]
then $A\in\F$, for otherwise, $A^{c}\in\F^{\#}$and thus $t\in adh_{\xi^{*}}A^{c}\cap A$
and $\lim_{\xi}\{t\}\cap A^{c}\neq\emptyset$ with $t\in A$, in contradiction
to $A$ $\xi^{\bullet}$-closed. Hence $A$ is $\xi^{*}$-open.}). Hence,
\begin{prop}
If $A$ is a $\xi$-open subset of $(X,\xi)$ then it is $\xi^{*}$-closed.
If $A$ is $\xi$-closed it is $\xi^{*}$-open.
\end{prop}

\begin{lem}
For every subset $A$ of a convergence space $(X,\xi)$, 
\[
\adh_{\xi^{*}}A\subset\bigcap_{O\in\O_{\xi},A\subset O}O,
\]
and the reverse inclusion is also true if points have closed limits,
for instance in a topological space.
\end{lem}

\begin{proof}
Suppose $t\in\adh_{\xi^{*}}A$, that is, $\lim_{\xi}\{t\}^{\uparrow}\cap A\neq\emptyset$.
Then $\lim_{\xi}\{t\}^{\uparrow}\cap O\neq\emptyset$ whenever $O\in\O_{\xi}$
with $A\subset O$ and thus $O\in\{t\}^{\uparrow}$, that is, $t\in O$.

Suppose now that points have closed limits. If $t\in O$ whenever
$O\in\O_{\xi}$ with $A\subset O$ then $\lim_{\xi}\{t\}^{\uparrow}\cap A\neq\emptyset$
for otherwise $O=(\lim_{\xi}\{t\}^{\uparrow})^{c}$ is an open set
containing $A$ but not $t$.
\end{proof}

In a topological space, a subset $A$ that is an intersection of open
sets, equivalently $A=\adh_{\xi^{*}}A$, is called \emph{saturated}. 

Let us say that a subset $A$ of a convergence space is \emph{point-determined
}if $\adh_{\xi}A\subset\adh_{\xi^{\bullet}}A$ (this is in fact an
equality) and \emph{dually point-determined }if $\adh_{\xi}A\subset\adh_{\xi^{*}}A$.

Note that a $\xi$-closed set is both point-determined and dually
point-determined, while a $\xi$-open set that is dually point-determined
is $\xi$-closed. We can see both properties as weak forms of closedness. 

\section{\label{sec:Space-of-(ultra)filtersSET}Space of (ultra)filters over
a set}

Consider on $\mathbb{F}X$ the convergence $\beta$ given by 
\begin{equation}
\lm_{\beta}\FF=\{\H\in\mathbb{F}X:\H\leq\int\mathfrak{F}\}\label{eq:limbeta}
\end{equation}
 for every $\FF\in\mathbb{FF}X$. By Lemma \ref{lem:trivialcontours}
(1), $\beta$ satisfies (\ref{eq:ptaxiom}) and by (2) it satisfies
(\ref{eq:monotonelim}), hence $\beta$ is a convergence. Moreover,
\[
\H\in\lm_{\beta}\FF\iff\FF\geq\alpha[\H]=\left\{ \alpha(H):H\in\H\right\} ,
\]
because $\H\leq\int\FF$ if every $H\in\H$ belongs to $\int\FF$,
equivalently, every $\alpha(H)\in\FF$. Hence $\beta$ is a pretopology
with vicinity filter 
\[
\V_{\beta}(\H)=\alpha[\H]^{\uparrow_{\mathbb{F}X}}.
\]

Moreover,
\begin{lem}
\label{lem:betaopenclosed}For every $A\subset X,$ the set $\alpha(A)$
is $\beta$-open and $\gamma(A)$ is $\beta$-closed.
\end{lem}

\begin{proof}
If $\H\in\lm_{\beta}\FF\cap\alpha(A)$ then $A\in\H$ and $\H\leq\int\FF$,
hence $A\in\int\FF$, equivalently, $\alpha(A)\in\FF$. Thus $\alpha(A)$
is $\beta$-open. In view of (\ref{eq:complalpha}), $\gamma(A)$
is $\beta$-closed. 
\end{proof}

Hence $\V_{\beta}(\H)$ has a filter-base composed of open sets and
thus $\V_{\beta}(\H)=\N_{\beta}(\H)$ is the neighborhood filter and
thus:
\begin{prop}
\label{prop:betatopwithXdensediscrete} The convergence $\beta$ is
a compact topology on $\mathbb{F}X$ and
\[
\{\alpha A:A\subset X\}
\]
is a base of open sets for $\beta$ while 
\[
\{\gamma A:A\subset X\}
\]
is a base of closed sets for $\beta$. Moreover, the topology induced
on $X\approx h(X)$ is the discrete topology and $X$ is a dense subset
of $(\mathbb{F}X,\beta)$. 
\end{prop}

\begin{proof}
We have already justified that $\beta$ isa topology. It is compact
because $\int\FF\in\lim_{\beta}\FF$ for every $\FF\in\mathbb{F}(\mathbb{F}X)$.
Moreover, $\alpha(A)\cap h(X)=\{\{x\}^{\uparrow}:x\in A\}$, that
is, $\alpha(A)\cap X=A$. Hence, every subset of $X$ is open for
the induced topology, that is, the topology induced by $\beta$ on
$X$ is discrete. Moreover, in view of Lemma \ref{lem:trivialcontours}(1),
\[
\F\in\lm_{\beta}h[\F]
\]
for every $\F\in\mathbb{F}X$, so that $h(X)\approx X$ is a dense
subspace of $(\mathbb{F}X,\beta)$.
\end{proof}

Note that $\beta$ is not Hausdorff on $\mathbb{F}X$, but:
\begin{cor}
The subspace $(\mathbb{U}X,\beta)$ of $(\mathbb{F}X,\beta)$ is the
usual Stone topology of $\mathbb{U}X$, which is compact Hausdorff
and zero-dimensional and has $X\approx h(X)$ as a discrete and dense
subspace.
\end{cor}

\begin{proof}
Of course, if $\FF\in\mathbb{UU}X$ then $\lim_{\beta}\FF\cap\mathbb{U}X=\{\int\FF\}$
and thus (\ref{eq:contourultra}) ensures that $(\mathbb{U}X,\beta)$
is compact Hausdorff. Moreover, (\ref{eq:beta}) ensures that $\{\beta A:A\subset X\}$
is both a base of open and a base of closed sets for $(\mathbb{U}X,\beta)$.
The argument of density of $X$ remains unchanged, except that it
is restricted to ultrafilters. 
\end{proof}

Moreover,
\begin{prop}
\label{prop:clusrebeta} For every $A\subset X$, the closure of $\alpha A$
in $(\mathbb{F}X,\beta)$ is given by
\[
\cl_{\beta}(\alpha A)=\gamma(A),
\]
and for every $\mathbb{D}\subset\mathbb{F}X$,
\[
\cl_{\beta}\mathbb{D}=\left\{ \H\in\mathbb{F}X:\H\subset\bigcup_{\D\in\mathbb{D}}\D\right\} =\left\{ \H\in\mathbb{F}X:\mathbb{D}\in\alpha[\H]^{\#}\right\} .
\]
\end{prop}

\begin{proof}
$\alpha(A)\subset\gamma(A)$ and $\gamma(A)$ is closed. Moreover,
if $\H\in\gamma(A),$ that is, $A\in\H^{\#}$ then there is $\F\geq\H\vee A$
so that $A\in\F$, that is, $\F\in\alpha(A)$ and $\H\leq\int\{\F\}^{\uparrow_{\mathbb{F}X}}=\F$
so that $\H\in\lm_{\beta}\{\F\}^{\uparrow_{\mathbb{F}X}}$ that is
$\gamma(A)\subset\cl_{\beta}\alpha(A)$, which yields equality.

To see the second part, note that $\H\in\cl_{\beta}\mathbb{D}$ if
and only if $\mathbb{D}\in\N_{\beta}(\H)^{\#}$, that is, for every
$H\in\H$, $\alpha(H)\cap\mathbb{D}\neq\emptyset$, that is, there
is $\D\in\mathbb{D}$ with $H\in\D$. In other words, $\H\in\cl_{\beta}\mathbb{D}$
if and only if $\H\subset\bigcup_{\D\in\mathbb{D}}\D$ and the last
equality is from (\ref{eq:grillalpha}).
\end{proof}

Note that for each $\FF\in\mathbb{F}(\mathbb{F}X)$, $\left\{ \alpha A:A\in\int\FF\right\} $
is a filter-base and generates a filter $\alpha[\int\FF]^{\uparrow}$
coarser than $\FF$ that satisfies $\int\alpha[\int\FF]^{\uparrow}=\int\FF$,
by (\ref{eq:contouralpha}). As $\lm_{\beta}\mathfrak{F}$ is determined
by $\int\FF$ we conclude that 
\begin{equation}
\lm_{\beta}\FF=\lm_{\beta}\alpha[\int\FF]^{\uparrow}=\lm_{\beta}\left(\FF\cap\alpha(\mathbb{P}X)\right)^{\uparrow},\label{eq:betaisalphareg}
\end{equation}
where $\alpha:\mathbb{P}X\to\mathbb{PF}X$ and $\alpha(\mathbb{P}X)=\left\{ \alpha A:A\in\mathbb{P}X\right\} $.

\subsection{Lifting filter-functors}

With a map $f:X\to Y$, we associate the map
\begin{eqnarray*}
\mathbb{F}f:\mathbb{F}X & \to & \mathbb{F}Y\\
\F & \mapsto & f[\F]^{\uparrow}.
\end{eqnarray*}

More generally, we will consider subfunctors $\mathbb{D}\subset\mathbb{F}$
of the filter functor $\mathbb{F}:\mathsf{Set}\to\mathsf{Set}$, that
is, $\mathbb{D}X\subset\mathbb{F}X$ for every set $X$ and $f[\D]^{\uparrow}\in\mathbb{D}Y$
whenever $\D\in\mathbb{D}X$ and $f:X\to Y$, so that 
\begin{eqnarray*}
\mathbb{D}f:\mathbb{D}X & \to & \mathbb{D}Y\\
\F & \mapsto & f[\F]^{\uparrow}
\end{eqnarray*}
is well-defined. 
\begin{rem}
\label{rem:contourintersection} Let us call such a subfunctor \emph{contour-compatible}
if 
\begin{equation}
\FF\in\mathbb{D}(\mathbb{D}X)\then\int\FF\in\mathbb{D}X.\label{eq:contuorcompatible}
\end{equation}
Note that contour-compatible subfunctors are precisely the submonads
of $(\mathbb{F},h,\int)$. Note also that if the class $\mathbb{F}_{0}$
of principal filters is contained in a contour-compatible class $\mathbb{D}$,
then applying (\ref{eq:contuorcompatible}) to a principal filter
$\FF$ yields that $\bigcap_{\D\in\mathbb{G}}\D\in\mathbb{D}X$ for
every non-empty $\mathbb{G}\subset\mathbb{D}X$.
\end{rem}

\begin{example}
\label{exa:contourcompatibleclasses} The classes $\mathbb{F}_{0}$
of principal filters, $\mathbb{F}_{1}$ of countably based filters,
$\mathbb{F}_{\wedge1}$ of countably complete filters, and $\mathbb{U}$
of ultrafilters and of course the class $\mathbb{F}$ of all filters,
are all subfunctors of $\mathbb{F}$, and all but $\mathbb{F}_{1}$
are contour-compatible. We have already observed (\ref{eq:contuorcompatible})
when $\mathbb{D}=\mathbb{U}$. If $\FF\in\mathbb{F}_{0}(\mathbb{F}_{0}X)$
then $\FF=\{\{A\}^{\uparrow_{X}}:A\in\A\}^{\uparrow_{\mathbb{F}_{0}X}}$
and, in view of Lemma \ref{lem:trivialcontours}(1), $\int\FF=\bigcap_{A\in\A}\{A\}^{\uparrow_{X}}=\{\bigcup\A\}^{\uparrow}\in\mathbb{F}_{0}X$.
If $\FF\in\mathbb{F}_{\wedge1}(\mathbb{F}_{\wedge1}X)$ and $\A$
is a countable subfamily of $\int\FF$ then $\alpha[\A]_{|\mathbb{F}_{\wedge1}X}=\{\alpha(A)\cap\mathbb{F}_{\wedge1}X:A\in\A\}$
is a countable subfamily of $\FF$ and thus 
\[
\bigcap_{A\in\A}\alpha(A)=\{\H\in\mathbb{F}_{\wedge1}X:\A\subset\H\}\in\FF
\]
because $\FF$ is countably complete. Moreover, $\bigcap\A\in\H$
for every $\H\in\bigcap_{A\in\A}\alpha(A)$ because $\H\in\mathbb{F}_{\wedge1}X$.
Hence 
\[
\bigcap\A\in\bigcap_{\{\H\in\mathbb{F}X:\A\subset\H\}}\H\subset\int\FF
\]
and $\int\FF\in\mathbb{F}_{\wedge1}X$.
\end{example}

\begin{lem}
\label{lem:fcontour} Let $\FF\in\mathbb{FF}X$ and $f:X\to Y$. Then
\[
\alpha A\in\mathbb{F}f[\FF]\iff\alpha(f^{-}A)\in\FF,
\]
so that,
\[
f[\int\FF]^{\uparrow}=\int\mathbb{F}f[\FF].
\]
\end{lem}

\begin{proof}
Let $A\in f[\int\FF]^{\uparrow}$, that is, there is $B\in\int\FF$
with $f(B)\subset A$. As $B\in\int\FF$, $\alpha B\in\FF$ so that
\[
\mathbb{F}f(\alpha B)=\{f[\H]:B\in\H\}\in\mathbb{F}f[\FF].
\]
Note that $f(B)\in\bigcap_{\H\in\alpha B}f[\H]=\bigcap_{\G\in\mathbb{F}f(\alpha B)}\G$.
Thus $f(B)$, hence $A$ belongs to $\int\mathbb{F}f[\FF]$. 

Conversely, if $A\in\int\mathbb{F}f[\FF]$, equivalently, $\alpha A\in\mathbb{F}f[\FF]$,
there is $\mathbb{C}\in\FF$ with 
\[
\mathbb{F}f(\mathbb{C})=\left\{ f[\H]:\H\in\mathbb{C}\right\} \subset\alpha A,
\]
that is $A\in f[\H],$equivalently, $f^{-}A\in\H$, whenever $\H\in\mathbb{C}$.
In other words, $\mathbb{C}\subset\alpha(f^{-}A)$ and $\alpha(f^{-}A)\in\FF$,
equivalently, $f^{-}A\in\int\FF$, that is, $A\in f[\int\FF]^{\uparrow}$. 
\end{proof}

\begin{thm}
\label{thm:Fbeta} Let $\mathbb{D}$ be a subfunctor of $\mathbb{F}$
and let $\mathbb{D_{\beta}}:\mathsf{Set}\to\mathsf{Top}$ be defined
by $\mathbb{D_{\beta}}(X)=(\mathbb{D}X,\beta)$ on objects and by
sending a map $f:X\to Y$ to the continuous map $\mathbb{D}_{\beta}f:(\mathbb{D}X,\beta_{X})\to(\mathbb{D}Y,\beta_{Y})$
with underlying $\mathsf{Set}$-map $\mathbb{D}f$. Then $\mathbb{D}_{\beta}$
is a functor.
\end{thm}

\begin{proof}
Let $\F\in\mathbb{D}X$ and $\FF\in\mathbb{FD}X$ with $\F\in\lim_{\beta_{X}}\FF$,
that is, $\F\leq\int\FF$. Then $f[\F]\leq f[\int\FF]$, that is,
$\mathbb{D}f(\F)\leq\int\mathbb{D}f[\FF]$ by Lemma \ref{lem:fcontour},
so that $\mathbb{D}f(\F)\in\lm_{\beta_{Y}}\mathbb{D}f[\FF]$ and $\mathbb{D}f$
is continuous.
\end{proof}

\section{\label{sec:Spaces-of-(ultra)filtersCONV}Spaces of (ultra)filters
over a convergence space}

Consider on $\mathbb{F}X$ the convergence $\alpha_{\xi}$ defined
by 
\[
\lm_{\alpha_{\xi}}\mathfrak{F}=\lm_{\beta}\FF\cup\alpha\left(\lm_{\xi}\int\mathfrak{F}\right),
\]
which is the infimum in preconvergences of the compact topology $\beta$
and of 
\global\long\def\pc{{(\alpha_{\xi})_{*}}}%
the preconvergence $\pc$ given by 
\[
\lm_{(\alpha_{\xi})_{*}}\FF=\alpha\left(\lm_{\xi}\int\mathfrak{F}\right).
\]

As $\xi\leq\tau$ means $\lim_{\tau}\subset\lim_{\xi}$ hence $\lim_{(\alpha_{\tau})_{*}}\FF\subset\lim_{\pc}\FF$,
\begin{equation}
\xi\leq\tau\leq\iota\then\pc\leq(\alpha_{\tau})_{*}\leq(\alpha_{\iota})_{*}\label{eq:orderalphastar}
\end{equation}
and $\H\in\lim_{(\alpha_{\iota})_{*}}\FF$ if and only if $\H=\{x\}^{\uparrow}=\int\FF$
for some $x\in X$ so that $\FF=\{\{x\}^{\uparrow_{X}}\}^{\uparrow_{\mathbb{F}X}}$
and $\alpha_{\iota}=\beta$. Hence, 
\begin{equation}
\xi\leq\tau\leq\iota\then\alpha_{\xi}\leq\alpha_{\tau}\leq\alpha_{\iota}=\beta.\label{eq:orderalpha}
\end{equation}

As noted before, for each $\FF\in\mathbb{F}(\mathbb{F}X)$, the collection
$\left\{ \alpha A:A\in\int\FF\right\} $ is a filter-base and generates
a filter $\alpha[\int\FF]^{\uparrow}$ coarser than $\FF$ that satisfies
$\int\alpha[\int\FF]^{\uparrow}=\int\FF$. As $\lm_{\pc}\mathfrak{F}$
and $\lm_{\alpha_{\xi}}\mathfrak{F}$ are determined by $\int\FF$
we conclude that 
\begin{equation}
\lm_{\pc}\FF=\lm_{\pc}\alpha[\int\FF]^{\uparrow}=\lm_{\pc}\left(\FF\cap\alpha(\mathbb{P}X)\right)^{\uparrow},\label{eq:alpha*int}
\end{equation}

and 
\begin{equation}
\lm_{\alpha_{\xi}}\FF=\lm_{\alpha_{\xi}}\alpha[\int\FF]^{\uparrow}=\lm_{\alpha_{\xi}}\left(\FF\cap\alpha(\mathbb{P}X)\right)^{\uparrow}\label{eq:alphaint}
\end{equation}
 where $\alpha:\mathbb{P}X\to\mathbb{PF}X$ and $\alpha(\mathbb{P}X)=\left\{ \alpha A:A\in\mathbb{P}X\right\} $.

Recall from \cite{hoffmann1977irreducible}(see also \cite{MYNARD2022108226})
that a filter $\F$ on a convergence space is called \emph{irreducible
}if $\lim\F\in\F$. Principal ultrafilters are irreducible on a convergence
space by (\ref{eq:ptaxiom}), but there may be others, though not
in a Hausdorff space.
\begin{prop}
\label{prop:irreducible} Given a convergence space $(X,\xi)$, the
preconvergence $\pc$ on $\mathbb{F}X$ is centered at each irreducible
filter, and only at irreducible filters. 
\end{prop}

\begin{proof}
$\H\in\lm_{\pc}\{\H\}^{\uparrow}$ if and only if $\lim_{\xi}\int\{\H\}^{\uparrow}\in\H$,
that is, in view of Lemma \ref{lem:trivialcontours}(1), if and only
if $\lim_{\xi}\H\in\H$, that is, if and only if $\H$ is an irreducible
filter on $(X,\xi)$.
\end{proof}

Let $\mathbb{F}_{i}X_{\xi}$ and $\mathbb{U}_{i}X_{\xi}$ denote the
sets of irreducible filters and irreducible ultrafilters on a convergence
space $(X,\xi)$. We may omit $\xi$ when no ambiguity exists.
\begin{cor}
\label{cor:spacesofirreduciblefilters} If $(X,\xi)$ is a convergence
space, the subspace $\mathbb{F}_{i}X_{\xi}$ of $(\mathbb{F}X,\pc)$
is a convergence space. Moreover, $\pc$ and $\alpha_{\xi}$ coincide
on $\mathbb{F}_{i}X_{\xi}$ (hence on its subspace $\mathbb{U}_{i}X_{\xi}$).
\end{cor}

\begin{proof}
By Proposition \ref{prop:irreducible}, $\pc$ is a convergence on
$\mathbb{F}_{i}X_{\xi}$, and if $\H\in\lm_{\beta}\FF$ in $\mathbb{F}_{i}X_{\xi}$,
that is, $\H\leq\int\FF$ then $\lim_{\xi}\H\subset\lim_{\xi}\int\FF$
and $\lim_{\xi}\H\in\H$, hence $\lim_{\xi}\int\FF\in\H$ and thus
$\H\in\alpha(\lim_{\xi}\int\FF)=\lim_{\pc}\FF$.
\end{proof}

Recall that we may identify $X$ with a subset of $\mathbb{U}X$ or
of $\mathbb{F}X$ via (\ref{eq:identifyxtoxpt}). If $(X,\xi)$ is
a convergence space, as every principal ultrafilter is irreducible,
$h(X)\subset\mathbb{U}_{i}X_{\xi}\subset\mathbb{F}_{i}X_{\xi}$ and
the preconvergence induced on $h(X)$ by $\pc$ is in fact the \emph{convergence}
induced by the convergence space $(\mathbb{U}_{i}X_{\xi},\alpha_{\xi})$
(or $(\mathbb{F}_{i}X_{\xi},\alpha_{\xi})$).
\begin{thm}
\label{thm:Xsubspaceoffilterspace} The convergence space $(X,\xi)$
is (homeomorphic to) a dense subspace of the convergence space $(\mathbb{F}_{i}X_{\xi},\alpha_{\xi})$
or of its subspace $(\mathbb{U}_{i}X_{\xi},\alpha_{\xi})$ (hence
a subspace of the preconvergence space $(\mathbb{F}X,\pc)$) and a
dense subspace of the convergence space $(\mathbb{F}X,\alpha_{\xi})$.
\end{thm}

\begin{proof}
If $\H\in\mathbb{F}X$ is seen as the filter $h[\H]\in\mathbb{FF}X$
then $\{x\}^{\uparrow}\in\lm_{\pc}h[\H]$ if and only if $\lim_{\xi}\int h[\H]\in\{x\}^{\uparrow}$.
In view of Lemma \ref{lem:trivialcontours}(1), this is equivalent
to $x\in\lm_{\xi}\H$, hence $(X,\xi)$ is homeomorphic to the subspace
$h(X)$ of $(\mathbb{U}_{i}X_{\xi},\alpha_{\xi})$, which is itself
a subspace of $(\mathbb{F}X,\pc)$ and of $(\mathbb{F}X,\alpha_{\xi})$
as the two structures coincide on $h(X)$. 

Moreover, $X\approx h(X)$ is dense in $(\mathbb{F}X,\alpha_{\xi})$
hence in its subspaces $(\mathbb{F}_{i}X_{\xi},\alpha_{\xi})$ and
$(\mathbb{U}_{i}X_{\xi},\alpha_{\xi})$, for 
\[
\H=\int h[\H]^{\uparrow}\in\lm_{\alpha_{\xi}}h[\H]^{\uparrow}
\]
 for every $\H\in\mathbb{F}X$. 
\end{proof}

If $(X,\xi)$ is Hausdorff, that is, every limit set has at most one
point, then $\lim_{\pc}\FF=\alpha(\lim_{\xi}\int\FF)$ is either empty
or a singleton of principal ultrafilter (of the unique limit point
of $\int\FF$). Moreover a subspace of a Hausdorff space is Hausdorff.
Hence,
\begin{prop}
$(X,\xi)$ is a Hausdorff (pre)convergence if and only if $(\mathbb{U}X,\pc)$
is Hausdorff if and only if $(\mathbb{F}X,\pc)$ is Hausdorff. Moreover,
$(X,\xi)$ is a compact Hausdorff preconvergence if and only if $(\mathbb{U}X,\pc)$
is a compact Hausdorff preconvergence.
\end{prop}

\begin{proof}
Suppose $(X,\xi)$ is a compact Hausdorff preconvergence and let $\FF\in\mathbb{UU}X$
then $\lim_{\pc}\FF=\alpha\Big(\lim_{\xi}\int\FF\Big)$ is a singleton
because $\int\FF\in\mathbb{U}X$ so that $\lim_{\xi}\int\FF$ is a
singleton. If conversely $(\mathbb{U}X,\pc)$ is a compact Hausdorff
preconvergence and $\U\in\mathbb{U}X$, then $h[\U]^{\uparrow}\in\mathbb{UU}X$
so that $\lim_{\pc}h[\U]^{\uparrow}=\alpha(\lim_{\xi}\int h[\U]^{\uparrow})=\alpha(\lim_{\xi}\U)$
is a singleton, so that $\lim_{\xi}\U$ is a singleton.
\end{proof}

Consider now $\hat{\xi}$ on $\mathbb{F}X$ defined by
\[
\H\in\lm_{\hat{\xi}}\FF\iff\lm_{\xi}\H\cap\lm_{\xi}\int\FF\neq\emptyset,
\]
that is, 
\[
\lm_{\hat{\xi}}\FF=\bigcup_{x\in\lm_{\xi}\int\FF}\xi^{-}(x).
\]

\begin{prop}
If $(X,\xi)$ is a convergence space then $(\mathbb{F}X,\hat{\xi})$
is a preconvergence space and its subspace $(\mathbb{F}_{\xi}X,\hat{\xi})$
is a convergence space. Moreover, if $\xi$ is $T_{1}$, the subset
$(X,\xi)$ is (homeomorphic to) a dense subspace of $(\mathbb{F_{\xi}}X,\hat{\xi})$.
\end{prop}

\begin{proof}
If $\mathfrak{G}\geq\FF$ then $\int\mathfrak{G}\geq\int\FF$ and
thus $\lim_{\xi}\int\mathfrak{G}\supset\lim_{\xi}\int\FF$, hence
$\lim_{\hat{\xi}}\mathfrak{G}\supset\lim_{\hat{\xi}}\FF$. 

If $\lim_{\xi}\H\neq\emptyset$ then $\H\in\lm_{\hat{\xi}}\{\H\}^{\uparrow}$
because $\int\{\H\}^{\uparrow}=\H$ so that 
\[
\lm_{\xi}\H\cap\lm_{\xi}\int\{\H\}^{\uparrow}=\lm_{\xi}\H\neq\emptyset.
\]

To see that $(X,\xi)$ is a dense subspace, first note that the (pre)convergence
induced on $X\sim h(X)$ by $\hat{\xi}$ is $\xi$. Indeed, if $x\in\lm_{\xi}\F$
then $h(x)\in\lim_{\hat{\xi}}h[\F]$ because $\int h[\F]=\F$ and
conversely, if $h(x)=\{x\}^{\uparrow}\in\lim_{\hat{\xi}}h[\F]$ then
$\lim_{\xi}\F\cap\lim_{\xi}\{x\}^{\uparrow}\neq\emptyset$, so that
$x\in\lim_{\xi}\F$ if $\lim\{x\}^{\uparrow}=\{x\}$, using the $T_{1}$
property. To see density, note that for any filter $\H\in\mathbb{F_{\xi}}X$,
$\H\in\lm_{\hat{\xi}}h[\H]$ because $\int h[\H]=\H$.
\end{proof}

Note that in general $\hat{\xi}$ is not comparable to $\beta$, $\pc$
or $\alpha_{\xi}$. However:
\begin{prop}
\label{prop:comparexihat} In restriction to the set $\mathbb{F}_{\xi}X$
of convergent filters, we have $\beta\geq\hat{\xi}$. If $\xi$ moreover
has closed limits, then $\pc\geq\hat{\xi}$ on $\mathbb{F}_{\xi}X$
so that $\alpha_{\xi}\geq\hat{\xi}$ on $\mathbb{F}_{\xi}X$. In restriction
to the set $\mathbb{F}_{i}X_{\xi}$ of irreducible filters, $\alpha_{\xi}\geq\hat{\xi}$
and this is an equality if $\xi$ is f-reciprocal.
\end{prop}

\begin{proof}
$\beta\geq\hat{\xi}$ on $\mathbb{F}_{\xi}X$ for $\int\FF\geq\H$
implies $\lim\H\cap\lim\int\FF\neq\emptyset$ when $\lim\H\neq\emptyset$.
If $\xi$ has closed limits and $\H\in\lm_{\pc}\FF$, that is, $\lim_{\xi}\int\FF\in\H$,
then $\lim_{\xi}\H\subset\lim_{\xi}\int\FF$ because limits are closed,
so that $\lim_{\xi}\H\cap\lim_{\xi}\int\FF\neq\emptyset$ because
$\H\in\mathbb{F}_{\xi}X$. Hence $\H\in\lm_{\hat{\xi}}\FF$.

On $\mathbb{F}_{i}X_{\xi}$, $\alpha_{\xi}=\pc$. Hence if $\H\in\lm_{\alpha_{\xi}}\FF$,
that is, $\lim_{\xi}\int\FF\in\H$, then $\lim_{\xi}\H\cap\lim_{\xi}\int\FF\neq\emptyset$
because $\lim_{\xi}\H\in\H$, so that $\alpha_{\xi}\geq\hat{\xi}$.
Conversely, if $\H\in\lm_{\hat{\xi}}\FF$, that is, $\lim_{\xi}\H\cap\lim_{\xi}\int\FF\neq\emptyset$
and $\xi$ is f-reciprocal, then $\lim_{\xi}\H=\lim_{\xi}\int\FF\in\H$.

Moreover, 
\end{proof}

\begin{lem}
If $(X,\xi)$ is f-reciprocal, then on $\mathbb{F}_{\xi}X$
\[
\{\H\in\mathbb{F}_{\xi}X:\H\#\int\FF\}\subset\lm_{\hat{\xi}}\FF.
\]
\end{lem}

\begin{proof}
If $\H\#\int\FF$ there is $\U\in\beta(\H\vee\int\FF)$ so that $\lim\H\cup\lim\int\FF\subset\lim\U$
so $\lim\H=\lim\int\FF=\lim\U$ because limit sets are non-empty and
$\xi$ is f-reciprocal. Thus $\H\in\lm_{\hat{\xi}}\FF$.
\end{proof}

A filter $\F$ on a convergence space $(X,\xi)$ is \emph{compact
at }$\A\subset\mathbb{P}X$ if 
\[
\mathbb{F}X\ni\H\#\F\then\adh_{\xi}\H\#\A.
\]
If $\F$ is compact at $\F$, we simply say that $\F$ is \emph{compact.}
If $\F$ is compact at $\{X\}$, we say that $\F$ is \emph{compactoid}.
Note that $K\subset X$ is compact if and only if $\{K\}^{\uparrow}$
is a compact filter, and relatively compact if and only if $\{K\}^{\uparrow}$
is a compactoid filter.

Recall that a convergence space is \emph{Noetherian }if its every
subset is compact (\footnote{Note that (\ref{eq:ptaxiom}) ensures that every finite convergence
space is Noetherian, but there are infinite Noetherian spaces.}). 
\begin{prop}
\cite[Lemmas 5,6]{MYNARD2022108226} \label{prop:Noetherian} The
following are equivalent for a convergence space $(X,\xi)$:
\begin{enumerate}
\item $(X,\xi)$ is Noetherian;
\item every filter on $X$ is compact;
\item every ultrafilter on $X$ is compact;
\item every ultrafilter on $X$ is irreducible.
\end{enumerate}
\end{prop}

\begin{cor}
Given a convergence space $(X,\xi)$, 
\begin{enumerate}
\item the preconvergence $\pc$ on $\mathbb{F}X$ is a convergence if and
only if $\xi$ is the antidiscrete topology;
\item the preconvergence $\pc$ on $\mathbb{U}X$ is a convergence if and
only if $\xi$ is a Noetherian space, in which case $\pc=\alpha_{\xi}$
on $\mathbb{U}X$.
\end{enumerate}
\end{cor}

\begin{proof}
(1): $\pc$ is a convergence on $\mathbb{F}X$ if and only if every
filter is irreducible, if and only if $\{X\}$ is irreducible, if
and only if $\lim\{X\}=X$, if and only if $(X,\xi)$ is antidiscrete. 

(2): $\pc_{|\mathbb{U}X}$ is a convergence if and only if $\lim_{\xi}\U\in\U$
for every $\U\in\mathbb{U}X$, that is, every ultrafilter is irreducible.
In view of Proposition \ref{prop:Noetherian}, this is equivalent
to $\xi$ being Noetherian. Since $\lim_{\xi}\int\mathfrak{U}\in\int\mathfrak{U}$
then $\int\mathfrak{U}\in\lim_{\pc}\mathfrak{U}$ and thus $\lim_{\pc}\mathfrak{U}=\lim_{\alpha_{\xi}}\mathfrak{U}$.
\end{proof}

\begin{rem}
\label{rem:alphaxiispointspace} Note that given a convergence space
$(X,\xi)$, the convergence space $(\mathbb{U}_{i}X_{\xi},\alpha_{\xi})$
coincides with the space of points $\pt_{\mathsf{Lat}}((\mathbb{P}X,\lim_{\xi}))$
of the same convergence space seen as a convergence lattice $(\mathbb{P}X,\lim_{\xi})$
as in \cite{FredetJean}, \cite{MYNARD2022108226}. Indeed, points
can then be identified with irreducible ultrafilters \cite{MYNARD2022108226}
and if $\FF\in\mathbb{F}\mathbb{U}_{i}X_{\xi}$ and $\U$ is an irreducible
ultrafilter, then $\U\in\lm_{\alpha_{\xi}}\FF$ if and only if $\lim_{\xi}\int\FF\in\U$,
that is, in the language of pointfree convergence of \cite{FredetJean},
$\U\in(\lim_{\mathbb{P}X}\FF^{\circ})^{\bullet}$ because 
\begin{eqnarray*}
\FF^{\circ} & = & \{A\in\mathbb{P}X:A^{\bullet}\in\FF\}\\
 & = & \{A\in\mathbb{P}X:\alpha(A)\cap\mathbb{U}_{i}X_{\xi}\in\FF\}\\
 & = & \int\FF.
\end{eqnarray*}
This space is instrumental in a construction of the sobrification
of a $T_{0}$ topological space. See \cite{MYNARD2022108226} for
details.
\end{rem}

\subsection{More liftings of filter-functors}

Let $\mathsf{Conv}_{*}$ denote the category of preconvergence spaces
and continuous maps.
\begin{thm}
\label{thm:Falphafunctors} Let $\mathbb{D}$ be a subfunctor of $\mathbb{F}$.
The maps $\mathbb{D_{\alpha_{*}}}:\mathsf{Conv}\to\mathsf{Conv}_{*}$
defined by $\mathbb{D_{\alpha_{*}}}((X,\xi))=(\mathbb{D}X,\pc)$ on
objects and sending a continuous map $f:(X,\xi)\to(Y,\tau)$ to $\mathbb{D}_{\alpha_{*}}f:(\mathbb{D}X,\pc)\to(\mathbb{D}Y,(\alpha_{\tau})_{*})$
with underlying $\mathsf{Set}$-map $\mathbb{D}f$, $\mathbb{D_{\alpha}}:\mathsf{Conv}\to\mathsf{Conv}$
defined by $\mathbb{D_{\alpha}}((X,\xi))=(\mathbb{D}X,\alpha_{\xi})$
on objects and sending a continuous map $f:(X,\xi)\to(Y,\tau)$ to
$\mathbb{D}_{\alpha}f:(\mathbb{D}X,\alpha_{\xi})\to(\mathbb{D}Y,\alpha_{\tau})$
with underlying $\mathsf{Set}$-map $\mathbb{D}f$, and $\mathbb{D_{\wedge}}:\Conv\to\Conv$
defined by $\mathbb{D_{\wedge}}((X,\xi))=(\mathbb{D}X,\hat{\xi})$
on objects and sending a continuous map $f:(X,\xi)\to(Y,\tau)$ to
$\mathbb{D}_{\wedge}f:(\mathbb{D}X,\hat{\xi})\to(\mathbb{D}Y,\hat{\tau})$
with underlying $\mathsf{Set}$-map $\mathbb{D}f$ are all functors.
\end{thm}

\begin{proof}
Let $\F\in\mathbb{D}X$ and $\FF\in\mathbb{FD}X$. Let $\F\in\lim_{\pc}\FF$,
that is, $\lim_{\xi}\int\FF\in\F$. Then $f(\lim_{\xi}\int\FF)\in f[\F]$
and by continuity of $f$, $f(\lim_{\xi}\int\FF)\subset\lim_{\tau}f[\int\FF]$
so that 
\[
\lm_{\tau}f[\int\FF]\in f[\F]=\mathbb{D}f(\F).
\]

By Lemma \ref{lem:fcontour}, we conclude that $\mathbb{D}f(\F)\in\lim_{(\alpha_{\tau})_{*}}\mathbb{D}f[\FF]$,
which shows that $\mathbb{D}_{\alpha_{*}}$ is a functor. 

If now $\F\in\lm_{\alpha_{\xi}}\FF$, then either $\F\leq\int\FF$
and the conclusion that $\mathbb{D}f(\F)\in\lim_{\alpha_{\tau}}\mathbb{D}f[\FF]$
follows from Theorem \ref{thm:Fbeta} because $\lim_{\beta_{Y}}\subset\lim_{\alpha_{\tau}}$,
or $\lim_{\xi}\int\FF\in\F$ and the conclusion follows from the fact
that $\mathbb{D}_{\alpha_{*}}$ is a functor.

Suppose $\H\in\lm_{\hat{\xi}}\FF$, that is, $\lim_{\xi}\H\cap\lim_{\xi}\int\FF\neq\emptyset$.
By continuity, 
\[
\emptyset\neq f(\lm_{\xi}\H\cap\lm_{\xi}\int\FF)\subset\lm_{\tau}f[\H]\cap\lm_{\tau}f[\int\FF]
\]
 so that $f[\H]=\mathbb{D}f(\H)\in\lim_{\hat{\tau}}\mathbb{D_{\wedge}}f[\FF]$
because $f[\int\FF]=\int\mathbb{D}f[\FF]$ by Lemma \ref{lem:fcontour}.
\end{proof}

Recall that $[X]^{<\infty}$ denotes the set of finite subsets of
$X$ and $[X]^{\leq\omega}$ denotes the set of countable subsets
of $X$. Let $\mathbb{\mathfrak{D}}$ be a class of collections of
filters, that is, $\mathfrak{D}$ is determined by its instantiations
$\DD X\subset\mathbb{P}(\mathbb{F}X)$ for every set $X$. A preconvergence
space $(X,\xi)$ is \emph{$\mathfrak{D}$-deep }if 
\[
\bigcap_{\D\in\mathbb{D}}\lm_{\xi}\D\subset\lm_{\xi}\bigcap_{\D\in\mathbb{D}}\D
\]
for every $\mathbb{D}\in\mathfrak{D}X$. By definition, a preconvergence
is \emph{pretopological }if it is $\mathbb{\DD}$-deep where $\DD X=\mathbb{P}(\mathbb{F}X)$.
Centered preconvergences that are pretopological in this sense are
exactly the pretopological convergences in the usual sense. By definition,
a preconvergence is \emph{pseudotopological }if it is $\mathbb{\DD}$-deep
where
\[
\DD X=\beta(\mathbb{F}X)=\{\beta\F:\F\in\mathbb{F}X\}
\]
 is the set of $\beta$-closed subsets of $\mathbb{U}X$. Centered
preconvergences that are pseudotopological in this sense are exactly
the pseudotopological convergences in the usual sense.

$\mathbb{\DD}$-deep preconvergences on $X$ where $\DD X=[\mathbb{F}X]^{<\infty}$
are called \emph{of finite depth\@. }Centered preconvergences of
finite depth are convergences of finite depth, or \emph{limit spaces,}
in the usual sense. A preconvergence is \emph{countably deep} if it
is $\mathbb{\DD}$-deep where $\DD X=[\mathbb{F}X]^{\leq\omega}$.
Let us denote by $\Conv_{\DD}$ (respectively $\mathsf{Conv}_{\DD*}$)
the full subcategory of $\mathsf{Conv}$ (respectively, of $\mathsf{Conv}_{*}$)
formed by $\DD$-deep convergence spaces (respectively, preconvergence
spaces). As convergence spaces of finite depth are often called \emph{limit
spaces}, let us denote by $\mathsf{Lim}$ and $\mathsf{Lim_{*}}$
the case $\DD X=[\mathbb{F}X]^{<\infty}$. Let us denote by $\mathsf{PsTop}$
and $\mathsf{PsTop}_{*}$ the case $\DD X=\beta(\mathbb{F}X)$.
\begin{thm}
Let $\mathbb{D}$ be a subfunctor of $\mathbb{F}$. The functor $\mathbb{D}_{\alpha_{*}}$
restricts to a functor $\mathbb{D}_{\alpha_{*}}:\mathsf{Lim}\to\mathsf{Lim_{*}}$.
\end{thm}

\begin{proof}
Suppose $(X,\xi)$ is a finitely deep convergence space and suppose
$\H\in\mathbb{D}X$ and $\H\in\bigcap_{\FF\in\mathbb{G}}\lm_{\pc}\FF$
for some finite subset $\mathbb{G}$ of $\mathbb{FD}X$. In other
words, $\lim_{\xi}\int\FF\in\H$ for every $\FF\in\mathbb{G}$ and
thus $\bigcap_{\FF\in\mathbb{G}}\lim_{\xi}\int\FF\in\H$ because $\mathbb{G}$
is finite. Because $\xi$ has finite depth,
\begin{eqnarray*}
\bigcap_{\FF\in\mathbb{G}}\lm_{\xi}\int\FF & = & \lm_{\xi}\bigcap_{\FF\in\mathbb{G}}\int\FF\\
 & = & \lm_{\xi}\int\bigcap_{\FF\in\mathbb{G}}\FF
\end{eqnarray*}
by Lemma \ref{lem:trivialcontours}(3). Hence $\lm_{\xi}\int\bigcap_{\FF\in\mathbb{G}}\FF\in\H$,
equivalently, $\H\in\lm_{\pc}\bigcap_{\FF\in\mathbb{G}}\FF$.

However, as finite depth is not preserved by infima, $\mathbb{F}_{\alpha}$
does not preserve this property:
\end{proof}

\begin{example}[A finite topological space $(X,\xi)$ whose filter space $(\mathbb{F}X,\alpha_{\xi})$
does not have even finite depth]
 Take for instance on $X=\{a,b,c\}$ the topology $\xi$ given by
the open sets $\{\emptyset,\{a\},\{a,b\},\{a,c\},\{a,b,c\}\}$:
\[
\xymatrix{ & a\ar[dl]\ar[dr]\\
b &  & c
}
\]
 Then consider the two ultrafilters on $\mathbb{F}X$ given by $\FF=\left\{ \left\{ a\right\} ^{\uparrow_{X}}\right\} ^{\uparrow_{\mathbb{F}X}}$
and $\mathfrak{G}=\left\{ \{b\}^{\uparrow_{X}}\right\} ^{\uparrow_{\mathbb{F}X}}$.
Then $\int\FF=\{a\}^{\uparrow}$ and thus $\FF$ $\alpha_{\xi}$-converges
to $\{b,c\}^{\uparrow}$ because $\lim\int\FF=\{a,b,c\}\in\{b,c\}^{\uparrow}$
and $\mathfrak{G}$ $\alpha_{\xi}$-converges to $\{b,c\}^{\uparrow}$
because $\{b,c\}^{\uparrow}\leq\int\mathfrak{G}$. But $\FF\cap\mathfrak{G}=\left\{ \{a\}^{\uparrow_{X}},\{b\}^{\uparrow_{X}}\right\} ^{\uparrow_{\mathbb{F}X}}$
and $\int(\FF\cap\mathfrak{G})=\{a,b\}^{\uparrow}$. Hence $\{b,c\}^{\uparrow}\nleq\int(\FF\cap\mathfrak{G})$
and $\lim\int(\FF\cap\mathfrak{G})=\{b\}\notin\{b,c\}^{\uparrow}$
so that $\{b,c\}^{\uparrow}\notin\lim_{\alpha_{\xi}}\FF\cap\mathfrak{G}$.
\end{example}

On the other hand, $\mathbb{F}_{\alpha_{*}}$ does not preserve the
pseudotopological or pretopological character of a space.
\begin{example}[A pseudotopological space $(X,\xi)$ with non-pseudotopological filter
spaces $(\mathbb{F}X,\pc)$]

Let $(\U_{n})_{n\in\mathbb{N}}$ be a sequence of distinct free ultrafilters
on $\mathbb{N}$, let $\F=\bigcap_{n\in\mathbb{N}}\U_{n}$, and let
$\xi$ denote the pseudotopology on $\mathbb{N}$ determined by the
following convergence on ultrafilters: if $\{x\}^{\uparrow}$ is a
principal ultrafilter then $\lim_{\xi}\{x\}^{\uparrow}=\{x\}$. If
$\U$ is a free ultrafilter and $\U\notin\beta\F$ then $\lim_{\xi}\U=\emptyset$.
If $\U=\U_{n}$ for some $n\in\mathbb{N}$ then $\lim_{\xi}\U=\{k\in\mathbb{N}:k\geq n\}$
and if $\U\in\beta\F\setminus\{\U_{n}:n\in\mathbb{N}\}$ then $\lim_{\xi}\U=\mathbb{N}$.
Note that 
\[
\lm_{\xi}\F=\bigcap_{\U\in\beta\F}\lm_{\xi}\U=\emptyset.
\]

Let $\FF:=h[\F]^{\uparrow}$ and let $\H=\{\{k\geq n\}:n\in\mathbb{N}\}^{\uparrow}\in\mathbb{FN}$.
For every $\UU\in\beta\FF$, $\int\UU\in\beta\F$ so that $\lim_{\xi}\int\UU\in\H$,
that is, $\H\in\lim_{\pc}\UU$. On the other hand, $\lim_{\xi}\int\FF=\emptyset\notin\H$
so that $\H\notin\lm_{\pc}\FF$ and $\pc$ is not pseudotopological.
\end{example}

However, the situation is different under the Hausdorff condition.
Let $\DD$ be a class of collection of filters and let us denote by
$\mathsf{HConv}_{\DD}$ and $\mathsf{HConv}_{\DD*}$ the full subcategories
of $\Conv_{\DD}$ and $\Conv_{\DD*}$ whose objects are Hausdorff.
Let $\mathbb{G}$ be a class of filters. If $\{\int\FF:\FF\in\mathbb{D}\}\in\mathbb{D}X$
whenever $\mathbb{D}\in\DD(\mathbb{G}X)$, we call the class $\DD$
$\int$\emph{-compatible} on $\mathbb{G}$.
\begin{lem}
The classes $\DD$ given by $\DD X=\mathbb{P}(\mathbb{F}X)$, and
$\DD X=[\mathbb{F}X]^{\leq\omega}$ are $\int$-compatible on $\mathbb{F}$
while $\DD X=\beta(\mathbb{F}X)$ is $\int$-compatible on $\mathbb{U}$.
\end{lem}

\begin{thm}
Let $\DD$ be a class of collection of filters that is $\int$-compatible
on $\mathbb{F}$. The functor $\mathbb{F}_{\alpha_{*}}$ restricts
to a functors $\mathbb{F}_{\alpha_{*}}:\mathsf{HConv}_{\DD}\to\mathsf{HConv}_{\DD*}$.
If $\DD$ is $\int$-compatible on $\mathbb{U}$ then and the functor
$\mathbb{U}_{\alpha_{*}}$ restricts to a functor $\mathbb{U}_{\alpha_{*}}:\mathsf{HConv}_{\DD}\to\mathsf{HConv}_{\DD*}$.
\end{thm}

\begin{proof}
Suppose now that $\xi$ is a Hausdorff $\DD$-deep convergence and
that for some $\mathbb{D}\in\DD(\mathbb{F}X)$, $\H\in\bigcap_{\FF\in\mathbb{D}}\lm_{\pc}\FF$,
that is, $\lim_{\xi}\int\FF\in\H$ for every $\FF\in\mathbb{D}$.
As $\xi$ is Hausdorff, there is $x\in X$ with $\H=\{x\}^{\uparrow}$
and $\lim_{\xi}\int\FF=\{x\}$ for every $\FF\in\mathbb{D}$. As $\int\bigcap_{\FF\in\mathbb{D}}\FF=\bigcap_{\FF\in\mathbb{D}}\int\FF$,
$\xi$ is $\DD$-deep, and $\{\int\FF:\FF\in\mathbb{D}\}\in\mathbb{D}X$
because $\DD$ is $\int$-compatible,
\[
\lm_{\xi}\int\bigcap_{\FF\in\mathbb{D}}\FF=\lm_{\xi}\bigcap_{\FF\in\mathbb{D}}\int\F=\bigcap_{\FF\in\mathbb{D}}\lm_{\xi}\int\FF=\{x\},
\]
and we conclude that $\H\in\lm_{\pc}\bigcap_{\FF\in\mathbb{D}}\FF$.
\end{proof}

\section{\label{sec:-Open--closed--and}$\alpha_{\xi}$-Open, closed, and
compact sets }

Note that 
\begin{lem}
If $\xi$ and $\tau$ are two (pre)convergences then
\[
\O_{\xi\wedge\tau}=\O_{\xi}\cap\O_{\tau}\text{ and }\C_{\xi\wedge\tau}=\C_{\xi}\cap\C_{\tau}.
\]
\end{lem}

\begin{proof}
Since $\T\xi\leq\xi$ and $\T\tau\leq\tau$, $\T(\T\xi\wedge\T\tau)\leq\T(\xi\wedge\tau)$,
that is, $\O_{\xi}\cap\O_{\tau}\subset\O_{\xi\wedge\tau}$. If now
$U\in\O_{\xi\wedge\tau}$ and $x\in\lm_{\xi}\F\cap U\subset\lim_{\xi\wedge\tau}\F\cap U$
then $U\in\F$ and similarly if $x\in\lim_{\tau}\F\cap U$ then $U\in\F$.
Hence $U\in\O_{\xi}\cap\O_{\tau}$.
\end{proof}

In particular, for $\alpha_{\xi}=\pc\wedge\beta$, since $\alpha(A)$
and $\beta(A)$ are $\beta$-open for every $A\subset X$, 
\begin{equation}
\alpha(A)\in\O_{\alpha_{\xi}}\iff\alpha(A)\in\O_{\pc}\text{ and }\beta(A)\in\O_{\alpha_{\xi}}\iff\beta(A)\in\O_{\pc}.\label{eq:removebetaforopen}
\end{equation}

\begin{lem}
If $\mathbb{D}\subset\mathbb{F}X$ is $\pc$-open, $\D\in\mathbb{D}$
is irreducible and $\D\leq\H$ then $\H\in\mathbb{D}$. If $\mathbb{D}\subset\mathbb{F}X$
is $\beta$-open, $\D\in\mathbb{D}$ and $\D\leq\H$ then $\H\in\mathbb{D}$.
Hence this is true of $\alpha_{\xi}$-open sets too.
\end{lem}

\begin{proof}
Since $\lim_{\xi}\D\subset\lim_{\xi}\H$ with $\lim_{\xi}\D\in\D$,
we conclude $\lim_{\xi}\H\in\D.$ Moreover, $\lim_{\xi}\int\{\H\}^{\uparrow_{\mathbb{F}X}}=\lim_{\xi}\H$
and thus $\D\in\lim_{\pc}\{\H\}^{\uparrow_{\mathbb{F}X}}$. As $\mathbb{D}$
is $\pc$-open, $\mathbb{D}\in\{\H\}^{\uparrow_{\mathbb{F}X}}$, that
is, $\H\in\mathbb{D}$.

If $\mathbb{D}$ is $\beta$-open and $\D\in\mathbb{D}$ there is
$A\subset X$ with $A\in\D\in\alpha(A)\subset\mathbb{D}$. If $\H\geq\D$
then $A\in\H$ and thus $\H\in\mathbb{D}$.
\end{proof}

\begin{thm}
\label{thm:alphagammacorrespondences} Let $(X,\xi)$ be a convergence
space and $A\subset X$.
\begin{enumerate}
\item The following are equivalent:
\begin{enumerate}
\item A is $\xi$-open;
\item $\alpha A$ is $\pc$-open;
\item $\alpha A$ is $\alpha_{\xi}$-open; 
\item $\beta A$ is $(\alpha\xi)_{*}$-open;
\item $\beta A$ is $\alpha_{\xi}$-open.
\end{enumerate}
\item The following are equivalent:
\begin{enumerate}
\item A is $\xi$-closed;
\item $\gamma A$ is $\pc$-closed;
\item $\gamma A$ is $\alpha_{\xi}$-closed; 
\item $\beta A$ is $(\alpha\xi)_{*}$-closed;
\item $\beta A$ is $\alpha_{\xi}$-closed.
\end{enumerate}
\item The following are equivalent:
\begin{enumerate}
\item A is $\xi$-compact;
\item $\beta A$ is $\pc$-compact.
\end{enumerate}
\end{enumerate}
\end{thm}

\begin{proof}
(1) $b\iff c$ and $d\iff e$ follow from (\ref{eq:removebetaforopen}). 

$a\then b\then d$: Suppose $A$ is $\xi$-open and $\F\in\lim_{\pc}\FF\cap\alpha A$,
that is, $\left(A\cap\lim_{\xi}\int\FF\right)\in\F$. Hence $A\cap\lim_{\xi}\int\FF\neq\emptyset$
and thus $A\in\int\FF$ because $A$ is $\xi$-open, equivalently,
$\alpha A\in\FF$ and thus $\alpha A$ is $\pc$-open. Then $\alpha A\cap\mathbb{U}X=\beta A$
is $\pc$-open in $\mathbb{U}X$.

$d\then a$: If $\beta A$ is $\pc$-open and $\lim_{\xi}\U\cap A\neq\emptyset$
for some $\U\in\mathbb{U}X$ then there is $\{x\}^{\uparrow}\in\beta A$
with $\lim_{\xi}\U\in\{x\}^{\uparrow}$, that is, $\{x\}^{\uparrow}\in\beta A\cap\lim_{\pc}\{\U\}^{\uparrow_{\mathbb{U}X}}$
and thus $\beta A\in\{\U\}^{\uparrow}$ by openness of $\beta A$,
equivalently, $\U\in\beta A$, equivalently, $A\in\U$. Hence $A$
is $\xi$-open.

(2) $A$ is $\xi$-closed if and only if $X\setminus A$ is $\xi$-open,
which, in view of (1) and (\ref{eq:complalpha}) is equivalent to
\[
\alpha(X\setminus A)=\mathbb{F}X\setminus\gamma A
\]
being $\pc$-open, equivalently $\alpha_{\xi}$-open, that is, $\gamma A$
being $\pc$-closed, equivalently $\alpha_{\xi}$-closed. As $\gamma A\cap\mathbb{U}X=\beta A$
and (\ref{eq:Ucompl}), the equivalence of (d) and (e) also follow
from (1).

(3) Suppose $A$ is $\xi$-compact. If $\mathfrak{U}\in\beta(\beta A)$,
then $\mathfrak{U}\in\mathbb{U}\mathbb{U}X$, so $\int\mathfrak{U}\in\mathbb{U}X$
by (\ref{eq:contourultra}) with $A\in\int\mathfrak{U}$ by (\ref{eq:contouralpha}),
giving $x\in\lim_{\xi}\int\mathfrak{U}\cap A$ by compactness, and
hence $\{x\}^{\uparrow}\in\beta A\cap\lim_{(\alpha_{\xi})_{*}}\mathfrak{U}$.
Suppose now $\beta A$ is $\pc$-compact and let $\U\in\beta A$.
Then $\{\U\}^{\uparrow}\in\beta(\beta A)$ and thus $\lim_{\pc}\{\U\}^{\uparrow}\cap\beta A\neq\emptyset$,
that is, $\beta(\lim_{\xi}\U)\cap\beta A\neq\emptyset$, equivalently,
$\lim_{\xi}\U\cap A\neq\emptyset$, so that $A$ is $\xi$-compact.
\end{proof}

\subsection{Alternative topologies on $\mathbb{F}X$}

Given a convergence (or topological) space $(X,\xi)$, consider the
following variants of the topology $\beta$ on $\mathbb{F}X$: the
topology $\betaO$ given by 
\[
\N_{\betaO}(\H)=\left\{ \alpha(U):U\in\O_{\xi}\cap\H\right\} ^{\uparrow}
\]
and the topology $\betaC$ given by 
\[
\N_{\betaC}(\H)=\{\alpha(C):C\in\C_{\xi}\cap\H\}^{\uparrow}.
\]

\begin{rem}
$\N_{\betaO}(\H)$ and $\N_{\betaC}(\H)$ are indeed filters, by (\ref{eq:alphaofintersection}).
To see that the corresponding pretopologies are topologies, it is
enough to note that $\alpha(U)$ is $\betaO$-open whenever $U\in\O_{\xi}$
(\footnote{If $\H\in\lm_{\betaO}\FF\cap\alpha(U)$, then $U\in\O_{\xi}\cap\H$
and thus $\alpha(U)\in\FF$.}) and that $\alpha(C)$ is $\betaC$-open whenever $C\in\C_{\xi}$
(\footnote{If $\H\in\lm_{\betaC}\FF\cap\alpha(C)$, then $C\in\C_{\xi}\cap\H$
and thus $\alpha(C)\in\FF$.}).
\end{rem}

Given Theorem \ref{thm:alphagammacorrespondences}, $\betaO$ is coarser
than $\T(\alpha_{\xi})$. Moreover, 
\begin{prop}
The topology induced by $\betaO$ on $h(X)\approx X$ is $\T\xi$
and that induced on $X$ by $\betaC$ satisfies $\N(x)=(\C_{\xi}\cap\{x\}^{\uparrow})^{\uparrow}=(\cl_{\T\xi}\{x\})^{\uparrow}$
for every $x\in X$ and is the Alexandrov topology $(\T\xi)^{*}$,
the specialization dual of $\T\xi$. 
\end{prop}

\begin{proof}
If $\H\in\mathbb{F}X$ is seen as the filter $h[\H]\in\mathbb{FF}X$
then $\{x\}^{\uparrow}\in\lm_{\betaO}h[\H]$ if and only if $h[\H]\geq\FF\geq\N_{\betaO}(\{x\}^{\uparrow})$,
that is, $\alpha(U)\in h[\H]$ whenever $U\in\O_{\xi}(x)$, equivalently,
$\O_{\xi}(x)\subset\int h[\H]=\H$, by Lemma \ref{lem:trivialcontours}(1).
Hence, the convergence induced on $X$ by $\beta_{\O_{\xi}}$ is $\T\xi$.

As for $\beta_{\O_{\xi}}$, $\{x\}^{\uparrow}\in\lim_{\beta_{\C_{\xi}}}h[\H]$
if and only if $\alpha(C)\in h[\H]$ for every $C\in\C_{\xi}\cap\{x\}^{\uparrow}$,
that is, $C\in\C_{\xi}\cap\{x\}^{\uparrow}\subset\int h[\H]=\H$.
Hence $\N(x)=(\C_{\xi}\cap\{x\}^{\uparrow})^{\uparrow}=\{\cl_{\T\xi}\{x\}\}^{\uparrow}$.
\end{proof}

\begin{rem}
In particular, if $\xi$ is $T_{1}$ then $\betaC$ induces the discrete
topology on $X$.
\end{rem}

\begin{cor}
The one-to-one map $h:X\to\mathbb{U}X$ given by $h(x)=\{x\}^{\uparrow}$
is an embedding of $(X,\xi)$ into $(\mathbb{U}X,\betaO)$ if and
only if $\xi$ is topological.
\end{cor}

\section{\label{sec:On--and}On $\mathbb{P}X\setminus\{\emptyset\}\equiv\mathbb{F}_{0}X$
and its subsets}

\global\long\def\rdc{\operatorname{rdc}}%
 Recall (e.g., \cite{DM.book}) that if $\FF\in\mathbb{F}(\mathbb{P}X)$
then its \emph{reduced filter} $\rdc\FF$ is a filter on $X$ given
by 
\[
\rdc\FF=\Big\{\bigcup_{D\in\mathbb{D}}D:\mathbb{D}\in\FF\Big\}^{\uparrow_{X}}.
\]

Identifying a subset $A$ of $X$ with its principal filter $\{A\}^{\uparrow}\in\mathbb{F}_{0}X$,
we may identify the non-empty subsets of $X$ with the subset $\mathbb{F}_{0}X$
of $\mathbb{F}X$ composed of principal (proper) filters. hence identifying
$\mathbb{F}_{0}X$ with $\mathbb{P}X\setminus\{\emptyset\}$.

Note that if $\FF\in\mathbb{F}(\mathbb{F}_{0}X)$ then its contour
\[
\int\FF=\bigcup_{\mathbb{D}\in\FF}\bigcap_{\{D\}^{\uparrow}\in\mathbb{D}}\{D\}^{\uparrow}=\bigcup_{\mathbb{D}\in\FF}\{\bigcup_{\{D\}^{\uparrow}\in\mathbb{D}}D\}^{\uparrow}=\rdc\FF
\]
is the reduced filter. Hence, we may consider $\beta$, $\pc$ and
$\alpha_{\xi}$ on $\mathbb{P}X\setminus\{\emptyset\}$ of a convergence
space $(X,\xi)$:

\begin{equation}
A\in\lm_{\beta}\FF\iff A\in\rdc\FF,\label{eq:PXbeta}
\end{equation}
\begin{equation}
A\in\lm_{\pc}\FF\iff A\subset\lm_{\xi}\rdc\FF,\label{eq:PXpc}
\end{equation}
and thus 
\[
A\in\lm_{\alpha_{\xi}}\FF\iff A\in\rdc\FF\text{ or }A\subset\lm_{\xi}\rdc\FF.
\]

Note that on $\mathbb{F}_{0}$, $\N_{\beta}(A^{\uparrow})=\{\alpha(B)\cap\mathbb{F}_{0}:A^{\uparrow}\in\alpha(B)\cap\mathbb{F}_{0}\}$
where $A^{\uparrow}\in\alpha(B)\cap\mathbb{F}_{0}$ if $A\subset B$
and $\alpha(B)\cap\mathbb{F}_{0}$ can be identified with $\{C\subset X:C\subset B\}$.
On the other hand, 
\[
\N_{\betaO}(A^{\uparrow})=\{\alpha(B)\cap\mathbb{F}_{0}:A^{\uparrow}\in\alpha(B)\cap\mathbb{F}_{0},B\in\O_{\xi}\}=\{\{C\subset X:C\subset B\}:B\in\O_{\xi}(A)\}
\]
is the neighborhood filter of $A$ in the upper Vietoris topology.
In other words, 
\begin{prop}
The topology $\beta$ induces the lower topology on $\mathbb{P}X\setminus\{\emptyset\}$
and the topology $\betaO$ induces the upper Vietoris topology on
$\mathbb{P}X\setminus\{\emptyset\}$. 
\end{prop}

\begin{rem}
Of course, this also applies to the subset $\C_{\xi}\setminus\{\emptyset\}$
of non-empty $\xi$-closed subsets of $X$ or the subset $\O_{\xi}\setminus\{\emptyset\}$
of non-empty $\xi$-open subsets of $X$ or the subset $\mathcal{K}_{\xi}\setminus\{\emptyset\}$
of non-empty $\xi$-compact subsets of $X$.
\end{rem}

On the other hand, 
\begin{prop}
The subspace $\mathbb{P}X\setminus\{\emptyset\}\equiv\mathbb{F}_{0}X$
of $(\mathbb{F}X,\pc)$ is pseudotopological whenever $\xi$ is pseudotopological
and pretopological whenever $\xi$ is pretopological. In this case,
$\V_{\pc}(A_{0})$ is non-degenerate if and only if $\bigcup_{x\in A_{0}}\V_{\xi}(x)$
has the finite intersection property, in which case,
\[
\V_{\pc}(A_{0})=\alpha\Big[\bigvee_{x\in A_{0}}\V_{\xi}(x)\Big]{}_{|\mathbb{F}_{0}X}\equiv\Big\{\{C\subset X:C\subset V\}:V\in\bigvee_{x\in A_{0}}\V_{\xi}(x)\Big\}^{\uparrow_{\mathbb{P}X}}.
\]
\end{prop}

\begin{proof}
To see that $(\mathbb{F}_{0}X,\pc)$ is pseudotopological when $\xi$
is, note that $A\in\bigcap_{\UU\in\beta\FF}\lim_{\pc}\UU$ means $A\subset\bigcap_{\UU\in\beta\FF}\lim_{\xi}(\rdc\UU)$.
Consider the filter
\[
\F=\bigcap_{\UU\in\beta\FF}\rdc\UU=\rdc(\bigcap_{\UU\in\beta\FF}\UU)=\rdc\FF.
\]
If $\U\in\beta\F=\beta(\rdc\FF)$ then there is $\UU\in\beta\FF$
with $\U\geq\rdc\UU$ by Proposition \ref{prop:betaofcontour}, so
that $A\subset\bigcap_{\U\in\beta\F}\lm_{\xi}\U=\lim_{\xi}\F$ because
$\xi$ is pseudotopological and then $A\in\lm_{\pc}\FF$.

To see that $(\mathbb{F}_{0}X,\pc)$ is pretopological when $\xi$
is, suppose $A_{0}\in\bigcap_{\FF\in\mathbf{F}}\lm_{\pc}\FF$, that
is, 
\[
A_{0}\subset\bigcap_{\FF\in\mathbf{F}}\lm_{\xi}\rdc\FF\subset\lm_{\xi}\bigcap_{\FF\in\mathbf{F}}\rdc\FF
\]
and $\bigcap_{\FF\in\mathbf{F}}\rdc\FF=\rdc(\bigcap_{\FF\in\mathbf{F}}\FF)$
by Lemma \ref{lem:trivialcontours}(3), because $\rdc\FF=\int\FF$.
Thus $A_{0}\in\lm_{\pc}\bigcap_{\FF\in\mathbf{F}}\FF$ and $\pc$
is pretopological. Moreover, if $\xi$ is pretopological
\[
\lm_{\xi}\bigcap_{\H\in\mathbb{F}X:A_{0}\subset\lm_{\xi}\H}\H=\bigcap_{A_{0}\subset\lm_{\xi}\H}\lm_{\xi}\H,
\]
so that there is the (possibly degenerate) coarsest filter $\A$ on
$X$ with $A_{0}\subset\lm_{\xi}\A$. Moreover,
\[
\widehat{\A}=\left\{ \alpha(A)\cap\mathbb{F}_{0}:A\in\A\right\} ^{\uparrow_{\mathbb{F}_{0}X}}\equiv\left\{ \{C\subset X:C\subset A\}:A\in\A\right\} ^{\uparrow_{\mathbb{P}X}}
\]
 is the coarsest $\FF$ filter on $\mathbb{P}X$ with $\rdc\FF=\A$,
hence the coarsest filter on $\mathbb{P}X$ with $A_{0}\in\lm_{\pc}\FF$.
In other words, $\V_{\pc}(A_{0})=\widehat{\A}.$
\end{proof}

\section{\label{sec:Continuity-of-selections}Continuity of selections}

\subsection{Filter-selection}

Recall that a \emph{selection} $\mathcal{S}(\cdot):X\to\mathbb{F}_{\xi}X$
of a convergence $\xi$ on $X$ (or \emph{filter-selection}) assigns
to each $x\in X$ a filter $\mathcal{S}(x)$ converging to $x$ (that
is, $x\in\lim_{\xi}\mathcal{S}(x)$).

\begin{thm}
If a convergence space $(X,\xi)$ is diagonal then every selection
$\sel\in\cont(\xi,\hat{\xi})$ . Moreover, the converse is true if
$\xi$ is f-reciprocal.
\end{thm}

\begin{proof}
if $\xi$ is diagonal then $\lim_{\xi}\H\subset\lim_{\xi}\int\sel[\H]$
for every selection $\sel:X\to\mathbb{F}X$. Then for every $x\in\lm_{\xi}\H$,
$\sel(x)\in\lm_{\hat{\xi}}\sel[\H]$ and thus $\sel\in\cont(\xi,\hat{\xi})$.

Suppose that all selections are continuous and let $\sel$ be a selection
and $x\in\lm_{\xi}\H$. By continuity, 
\[
\sel(x)\in\lm_{\hat{\xi}}\sel[\H]=\bigcup_{t\in\lm_{\xi}\int\sel[\H]}\xi^{-}(t).
\]
In other words, there is $t\in\lm_{\xi}\int\sel[\H]\cap\lm_{\xi}\sel(x)$.
By f-reciprocity, $x\in\lm_{\xi}\sel(x)=\lm_{\xi}\int\sel[\H]$.
\end{proof}

However, the converse is false in general:
\begin{example}
\label{exa:nondiagwithhatcont} Consider on $\{0,1,2\}$ the convergence
$\xi$ based in ultrafilters determined by $\lim_{\xi}\{0\}^{\uparrow}=\{0,1\}$,
$\lim_{\xi}\{1\}^{\uparrow}=\{1,2\}$ and $\lim_{\xi}\{2\}^{\uparrow}=\{2,0\}$
(and $\lim\F=\emptyset$ if $\F$ is not an ultrafilter).
\[
\xymatrix{0\ar[r] & 1\ar[d]\\
 & 2\ar[ul]
}
\]

This convergence is not diagonal: taking the selection $\mathcal{S}:X\to\mathbb{U}X$
defined by $\mathcal{S}(0)=\{2\}^{\uparrow}$, $\mathcal{S}(1)=\{1\}^{\uparrow}$
and $\mathcal{S}(2)=\{2\}^{\uparrow}$, $\F=\{0\}^{\uparrow}$, then
$1\in\lm_{\xi}\F$ but $1\notin\lm_{\xi}\int\mathcal{S}[\F]=\lim_{\xi}\mathcal{S}(0)$.
On the other hand, all selections are $\hat{\xi}$-continuous. Indeed,
if $x\in\lm_{\xi}\F$ then $\F=\{t\}^{\uparrow}$ for some $t\in\{0,1,2\}$
and thus $\int\sel[\F]=\sel(t)$ and $\sel(x)$ and $\sel(t)$ are
principal ultrafilters, with $\xi$-limits among $\{0,1\}$, $\{1,2\}$,
and $\{2,0\}$ which intersect pairwise. Hence $\lm_{\xi}\sel(x)\cap\lm_{\xi}\int\sel[\F]\neq\emptyset$,
that is, $\sel(x)\in\lm_{\hat{\xi}}\sel[\F]$. 
\end{example}

\begin{prop}
If all selections of a convergence space $(X,\xi)$ are $\beta$-continuous,
i.e., $\mathcal{S\in\cont}(\xi,\beta)$ for every selection $\sel$,
then $\xi$ is diagonal. Moreover, if $\xi$ is a pretopology, then
$\xi$ is topological if and only if $\V_{\xi}(\cdot)\in\cont(\xi,\beta)$.
\end{prop}

\begin{proof}
$\sel\in\cont(\xi,\beta)$ if and only if $\sel(x)\in\lm_{\beta}\sel[\F]$,
that is, $\sel(x)\leq\int\sel[\F]$, whenever $x\in\lm_{\xi}\F$.
Hence, $x\in\lm_{\xi}\int\sel[\F]$ because $x\in\lm_{\xi}\sel(x)$
and thus $\xi$ is diagonal.

If $(X,\xi)$ is a pretopological space then $(X,\xi)$ is topological
if and only if it is diagonal. Moreover, the diagonality condition
becomes $\int\V_{\xi}[\V_{\xi}(x)]\geq\V_{\xi}(x)$ for all $x$,
which is equivalent to $\V_{\xi}(\cdot)\in\cont(\xi,\beta)$.
\end{proof}

\begin{example}[A topology with a selection $\sel\notin\cont(\xi,\beta)$]
 \label{exa:noncontbetaselection} Let $X$ be an infinite set and
$\xi$ denote a topology with only non-isolated point $x_{0}$ defined
by $\N_{\xi}(x_{0})=\F\wedge\{x_{0}\}^{\uparrow}$ where $\F$ is
a free filter that is not an ultrafilter. Let $\sel$ be the selection
given by $\sel(x)=\{x\}^{\uparrow}$ for every $x\neq x_{0}$ and
$\sel(x_{0})=\U$ where $\U\in\beta\F$. Then $\int\sel[\N_{\xi}(x_{0})]=\F\ngeq\sel(x_{0})=\U$
and $\sel\notin\cont(\xi,\beta)$.
\end{example}

\begin{prop}
If all selections of a convergence space $(X,\xi)$ are $\pc$-continuous,
i.e., $\mathcal{S\in\cont}(\xi,\pc)$ for every selection $\sel$,
then every $\xi$-convergent filter is irreducible, and the converse
is true if $\xi$ is a topology.
\end{prop}

\begin{proof}
$\sel\in\cont(\xi,\pc)$ if and only if $\sel(x)\in\lm_{\pc}\sel[\F]$,
that is, $\lim_{\xi}\int\sel[\F]\in\sel(x)$, whenever $x\in\lm_{\xi}\F$.
In particular, $\F=\{x\}^{\uparrow}$ yields that the filter $\sel(x)$
is irreducible. As we have this for all selections, all convergent
filters must be irreducible.

Assume now that $\xi$ is a topology in which all convergent filters
are irreducible, equivalently, $x\in\lim_{\xi}\N_{\xi}(x)\in\N_{\xi}(x)$
for all $x\in X$, and let $\sel$ be a $\xi$-selection, so that
$\sel(\cdot)\geq\N_{\xi}(\cdot)$ and $x\in\lim_{\xi}\F$, that is,
$\F\geq\N_{\xi}(x)$. Then 
\[
\int\sel[\F]\geq\int\N_{\xi}(\N_{\xi}(x))=\N_{\xi}(x),
\]
where the last equality follows from diagonality. Hence $\lim_{\xi}\N_{\xi}(x)\subset\lim_{\xi}\int\sel[\F]$
and $\lim_{\xi}\N_{\xi}(x)\in\N_{\xi}(x)$ so that $\lim_{\xi}\int\sel[\F]\in\N_{\xi}(x)\subset\sel(x)$
and $\sel\in\cont(\xi,\pc)$.
\end{proof}

However, the converse is not true in general:
\begin{example}
\label{exa:discselection} Let $X=\{0,1,2\}$ with the convergence
$\xi$ given by $\lim_{\xi}\{0\}^{\uparrow}=\{0\}$, $\lim_{\xi}\{1\}^{\uparrow}=\{0,1\}$,
$\lim_{\xi}\{2\}^{\uparrow}=\{1,2\}$ and $\lim_{\xi}\F=\emptyset$
whenever $\F$ is not an ultrafilter. Clearly, all convergent filters
are irreducible. Consider the selection $\sel$ given by $\sel(0)=\{0\}^{\uparrow}$,
$\sel(1)=\sel(2)=\{2\}^{\uparrow}$ and let $\F=\{1\}^{\uparrow}$
so that $0\in\lim_{\xi}\F$ but $\int\sel[\F]=\sel(1)=\{2\}^{\uparrow}$
so that $\lim\int\sel[\F]=\{1,2\}\notin\sel(0)$, that is, $\sel(0)\notin\lim_{\pc}\sel[\F]$
and $\sel$ is discontinuous.
\end{example}

\begin{rem}
Note that if $\xi$ is Hausdorff then the only irreducible filters
are principal ultrafilters. Hence, if $\xi$ is Hausdorff, the condition
that all the convergent filters are irreducible is equivalent to $\xi$
being the discrete topology.
\end{rem}

A convergence $\xi$ is \emph{strongly} $\sel$-\emph{diagonal} (for
a given filter-selection $\sel$ of $\xi$) if for every $\F\in\mathbb{F}X$
and $x_{0}\in\lim_{\xi}\F$,
\[
\lm_{\xi}\sel(x_{0})\subset\lm_{\xi}\int\sel[\F],
\]
so that in particular $x_{0}\in\lim_{\xi}\int\sel[\F]$. A convergence
is \emph{strongly diagonal }if it is strongly $\sel$-diagonal for
every filter-selection $\sel$ of $\xi$. 

\begin{prop}
\label{prop:stronglydiagisdiagandfreciproc} A convergence space is
strongly diagonal if and only if it is diagonal and f-reciprocal. 
\end{prop}

\begin{proof}
Let $x_{0}\in\lim\F\cap\lim\G$. Pick $\sel$ by $\sel(x_{0})=\G$
and $\sel(x)=\{x\}^{\uparrow}$ if $x\neq x_{0}$. If $x_{0}\notin\ker\F=\bigcap\F$
then $\int\sel[\F]=\F$ satisfies $\lim\G\subset\lim\F$. If $x_{0}\in\ker\F$
the $\int\sel[\F]=\F\cap\G$ and 
\[
\lim\G\subset\lim\F\cap\G\subset\lim\F.
\]
Exchanging the role of $\F$ and $\G$, we obtain $\lim\F=\lim\G$. 

If $\xi$ is diagonal and f-reciprocal, $\sel$ is a selection and
$x_{0}\in\lm_{\xi}\F$ then $x_{0}\in\lm_{\xi}\int\sel[\F]\cap\lm_{\xi}\sel(x_{0})$
so that $\lim_{\xi}\int\sel[\F]=\lim_{\xi}\sel(x_{0})$ because $\xi$
is f-reciprocal.
\end{proof}

In particular, a Hausdorff diagonal convergence is strongly diagonal.

Note that a strongly diagonal convergence is diagonal, but not conversely,
as every non f-reciprocal topology is diagonal but not strongly diagonal,
in view of Proposition \ref{prop:stronglydiagisdiagandfreciproc}.
For instance, in the cofinite topology of an infinite set $X$, limits
of free filters are $X$ while those of principal ultrafilters are
singletons, so that the topology is not f-reciprocal.

\begin{thm}
Let $(X,\xi)$ be a convergence with closed limits and let $\sel$
be a filter-selection of $\xi$. If $\mathcal{S}:(X,\xi)\to(\mathbb{F}_{\xi}X,\alpha_{\xi})$
is continuous then $\xi$ is strongly $\sel$-diagonal.
\end{thm}

\begin{proof}
Suppose $\sel$ is $\alpha_{\xi}$-continuous and $x_{0}\in\lim_{\xi}\F$.
By continuity of $\mathcal{S}$, the filter 
\[
\sel[\F]=\left\{ \left\{ \sel(x):x\in F\right\} :F\in\F\right\} 
\]
 converges to $\mathcal{S}(x_{0})$ in $\alpha_{\xi}$, that is, either
$\sel(x_{0})\leq\int\sel[\F]$ or $\lim_{\xi}\int\sel[\F]\in\sel(x_{0})$.
In the first case,
\[
\int\sel[\F]=\bigcup_{F\in\F}\bigcap_{x\in F}\sel(x)
\]
is finer than $\sel(x_{0})$ hence $\lim_{\xi}\sel(x_{0})\subset\lim_{\xi}\int\sel[\F]$.
In the second case, $x_{0}\in\lim_{\xi}\sel(x_{0})\subset\lim_{\xi}\int\sel[\F]$
because limits are closed.
\end{proof}

\begin{cor}
\label{cor:freciprocaleq} The following are equivalent for a f-reciprocal
convergence:
\begin{enumerate}
\item $\xi$ is diagonal;
\item $\xi$ is strongly diagonal;
\item all selections are $\hat{\xi}$-continuous.
\end{enumerate}
\end{cor}

To summarize:
\[
\xymatrix{\text{all selections are \ensuremath{\beta}-continuous\ar[d]}\ar[r]\ar[rd] & \text{all selections are }\hat{\xi}\text{-continuous.}\ar@{.>}@/^{1pc}/[d]^{\text{f-reciprocal}}\\
\text{all selections are \ensuremath{\alpha_{\xi}}-continuous\;\;\;\ensuremath{\ar[d]^{\text{limits}}_{\text{closed}}}} & \text{\ensuremath{\xi} is diagonal\ar[u]}\\
\text{\ensuremath{\xi}is strongly diagonal}\ar@{=}[r] & \text{\ensuremath{\xi} is diagonal and f-reciprocal}\ar[u]
}
\]

In particular, 
\[
\xymatrix{\text{all selections are \ensuremath{\beta}-continuous}\ar[r] & \ensuremath{\xi}\text{ is diagonal}\ar[r] & \text{all selections are }\hat{\xi}\text{-continuous,}}
\]
and none of these implications can be reversed in general, given Example
\ref{exa:noncontbetaselection} and Example \ref{exa:nondiagwithhatcont}.
\begin{rem}
Note that in view of Corollary \ref{cor:freciprocaleq}, every f-reciprocal
non-topological pretopology $\xi$, in particular every Hausdorff
non-topological pretopology, has a $\xi$ -selection $\mathcal{S}\notin\cont(\xi,\hat{\xi})$
because it is not diagonal.
\end{rem}

\begin{prop}
Let $(X,\xi)$ be a convergence space. If all $\xi$-selections $\sel\in\cont(\xi,\hat{\xi})$
then adherences are dually-point determined. In particular, if $\xi$
is $T_{1}$, then adherences are closed.
\end{prop}

\begin{proof}
Suppose $x\in\adh_{\xi}(\adh_{\xi}\H)\setminus\adh_{\xi}\H$. There
is $\U\in\beta(\adh_{\xi}\H)$ with $x\in\lm_{\xi}\U$ and for every
$t\in\adh_{\xi}\H$ there is $\U_{t}\in\beta(\H)$ with $t\in\lm_{\xi}\U_{t}$.
Let $\sel:X\to\mathbb{F}_{\xi}X$ be defined by $\sel(t)=\U_{t}$
for every $t\in\adh_{\xi}\H$ and $\sel(t)=\{t\}^{\uparrow}$ if $t\notin\adh_{\xi}\H$.
In particular, $\sel(x)=\{x\}^{\uparrow}$. By continuity of $\sel$,
$\sel(x)\in\lm_{\hat{\xi}}\sel[\U]$, that is, there is 
\[
t\in\lm_{\xi}\sel(x)\cap\lm_{\xi}\int\sel[\U]=\lm_{\xi}\{x\}^{\uparrow}\cap\lm_{\xi}\int\sel[\U]\neq\emptyset.
\]
Since $\int\sel[\U]\in\beta(\H)$, $t\in\adh_{\xi}\H\cap\lm_{\xi}\{x\}^{\uparrow}$
and $x\in\adh_{\xi^{*}}(\adh_{\xi}\H)$.
\end{proof}

\subsection{Limit-selections}

Dually to a \emph{(filter)-selection} $\mathcal{S}(\cdot):X\to\mathbb{F}_{\xi}X$
of a convergence $\xi$ on $X$, that selects at each $x\in X$ a
filter $\mathcal{S}(x)$ converging to $x$ (that is, $x\in\lim_{\xi}\mathcal{S}(x)$),
we can consider a \emph{limit-selection $\ell:\mathbb{F_{\xi}}X\to X$
}selecting\emph{ }for each convergent filter one of its limit points.
Hence $\ell(\F)\in\lim_{\xi}\F$.

A limit-selection is called \emph{centered }if $\ell(\{x\}^{\uparrow})=x$
for every $x\in X$. Note that if $\ell$ is a centered limit-selection
then $c(A)=\ell(\alpha(A)\cap\mathbb{F}_{\xi}X)$ defines a pretopological
closure, hence a pretopology $\xi_{\ell}$ which is $T_{1}$ and finer
than $\xi$. Hence regularity of $\xi$ implies $\xi_{\ell}$-regularity
for every centered limit-selection $\ell$, but not conversely, even
for a finite topological space:
\begin{example}[A non-regular convergence $\xi$ that is $\xi_{\ell}$-regular for
every centered limit-selection $\ell$]
 Let $\xi$ be the Sierpinski topology on $\{0,1\}$ so that $\lim\{0\}^{\uparrow}=\{0,1\}$,
$\lim\{1\}^{\uparrow}=\{1\}=\lim\{0,1\}^{\uparrow}$. The only centered
limit-selection $\ell$ is given by $\ell(\{0\}^{\uparrow})=0$ and
$\ell(\{1\}^{\uparrow})=1=\ell(\{0,1\}^{\uparrow})$ so that $\xi_{\ell}$
is discrete and thus $\xi$ is $\xi_{\ell}$-regular. However, $\xi$
is not regular for $\adh^{\natural}_{\xi}\{0\}^{\uparrow}=\{0,1\}^{\uparrow}$
does not converge to $0$.
\end{example}

However, note that if $\xi$ is Hausdorff then there is a unique limit-selection
$\ell:\mathbb{F}_{\xi}X\to X$ with $\ell(\F)=\lim_{\xi}\F$ which
is a singleton and $\xi_{\ell}=\S_{0}\xi$, so that $\xi_{\ell}$-regular
and regular coincide in this case. 
\begin{lem}
\label{lem:lofFrefines} If $\ell$ is a centered limit-selection
of $\xi$ and $\FF\in\mathbb{F}(\mathbb{F}_{\xi}X)$ then 
\[
\adh^{\natural}_{\xi_{\ell}}\int\FF=\ell[\alpha[\int\FF]]\leq\ell[\FF].
\]
\end{lem}

\begin{proof}
For each $A\in\int\FF$, $\alpha(A)\in\alpha[\int\FF]\leq\FF$ and
$\ell(\alpha A\cap\mathbb{F}_{\xi}X)=$$\adh_{\xi_{\ell}}A$, so that
$\adh_{\xi_{\ell}}A\in\ell[\alpha[\int\FF]]$. On the other hand,
if $B\in\ell[\alpha[\int\FF]],$ there is $A\in\int\FF$ with $\ell(\alpha(A))\subset B$,
that is, $\adh_{\xi_{\ell}}A\subset B$ and $B\in\adh^{\natural}_{\xi_{\ell}}\int\FF$.
\end{proof}

Let $\ell$ be a centered limit-selection of $\xi$. A convergence
$\xi$ is \emph{$\ell$-selectively regular }if 
\begin{equation}
\ell(\F)\in\lm_{\xi}\adh^{\natural}_{\xi_{\ell}}\F\label{eq:selectivelyreg}
\end{equation}
for every $\F\in\mathbb{F_{\xi}}X$, and \emph{selectively regular}
if it is $\ell$-selectively regular for all centered limit-selection
$\ell$. Note that a $\xi_{\ell}$-regular convergence is $\ell$-selectively
regular, and conversely among f-reciprocal spaces, but not in general:
\begin{example}[An $\ell$-selectively regular topology $\xi$ that is not $\xi_{\ell}$-regular]
 Let $X=\mathbb{N}\cup\{a,b\}$ where $a,b\notin\mathbb{N}$ and
$a\neq b$ endowed with the pretopology given by $\V_{\xi}(n)=\{n\}^{\uparrow}$
for every $n\in\mathbb{N}$, $\V_{\xi}(b)=\F_{0}\wedge\{b\}^{\uparrow}$,
and $\V_{\xi}(a)=\F_{0}\wedge\{a,b\}^{\uparrow}$ where $\F_{0}=\{F\subset X:\card(\mathbb{N}\setminus F)<\infty\}$
is the filter on $X$ generated by the cofinite filter on $\mathbb{N}$.
It is easily seen to be a topology so $\V_{\xi}(\cdot)=\N_{\xi}(\cdot)$.
Note that $a\in\lm_{\xi}\F$ for every convergent filter $\F$ other
than principal ultrafilters of points of $\mathbb{N}$. Consider the
centered limit-selection $\ell$ defined by
\[
\ell(\F)=\begin{cases}
n & \text{if }\F=\{n\}^{\uparrow}\text{ for }n\in\mathbb{N}\\
b & \text{if }\F=\{b\}^{\uparrow}\\
a & \text{for all other }\F\in\mathbb{F}_{\xi}X
\end{cases}.
\]
Let us make $\adh_{\xi_{\ell}}$ explicit. It is clear that $n\in\mathbb{N}$
belongs to $\adh_{\xi_{\ell}}A$ if and only if it belongs to $A$
and similarly $b\in\adh_{\xi_{\ell}}A$ if and only if $b\in A$.
In contrast, $a\in\adh_{\xi_{\ell}}A$ if and only if $a\in A$ or
$A\cap\mathbb{N}$ is infinite. In other words,
\[
\adh_{\xi_{\ell}}A=\begin{cases}
A\cup\{a\} & \card(A\cap\mathbb{N})=\infty\\
A & \card(A\cap\mathbb{N})<\infty
\end{cases}.
\]
The topology $\xi$ is $\ell$-selectively regular. Indeed, if $\F$
is a principal ultrafilter of a point of $\mathbb{N}\cup\{b\}$ then
$\adh^{\natural}_{\xi_{\ell}}\F=\F$ so $\ell(\F)\in\lm_{\xi}\adh^{\natural}_{\xi_{\ell}}\F$.
If $\F$ is any other convergent filter, $\ell(\F)=a$ and every $V\in\N_{\xi}(a)$
are of the form $V=\{a,b\}\cup F$, where $F\in\F_{0}$, so that $\adh_{\xi_{\ell}}V=V$.
Hence $\adh^{\natural}_{\xi_{\ell}}\F\geq\N_{\xi}(a)$ and $\ell(\F)\in\lm_{\xi}\adh^{\natural}_{\xi_{\ell}}\F$.

On the other hand, $\xi$ is not $\xi_{\ell}$-regular. Indeed, $\adh^{\natural}_{\xi_{\ell}}\F_{0}=\F_{0}\wedge\{a\}^{\uparrow}$
and thus $b\notin\lim_{\xi}\adh^{\natural}_{\xi_{\ell}}\F_{0}$ even
though $b\in\lm_{\xi}\F_{0}$. 
\end{example}

\begin{thm}
\label{thm:betalimitselcont} Let $(X,\xi)$ be a convergence space
and let $\ell$ be a centered limit-selection. The convergence $\xi$
is $\ell$-selectively regular if and only if $\ell:(\mathbb{F}_{\xi}X,\beta)\to(X,\xi)$
is continuous. 
\end{thm}

\begin{proof}
Let $\H\in\lim_{\beta}\FF$, that is, $\H\leq\int\FF$, so that $\lim_{\xi}\H\subset\lim_{\xi}\int\FF$.
By $\ell$-selective regularity 
\[
\ell(\H)\in\lm_{\xi}\adh^{\natural}_{\xi_{\ell}}\H\subset\lm_{\xi}\adh^{\natural}_{\xi_{\ell}}\int\FF\subset\lm_{\xi}\ell[\FF],
\]
with the second inclusion following from Lemma \ref{lem:lofFrefines}.
Hence $\ell$ is continuous.

Conversely, if $\ell:(\mathbb{F}_{\xi}X,\beta)\to(X,\xi)$ is continuous
and $\F\in\mathbb{F}_{\xi}X$, there is $\FF\in\mathbb{FF}X$ with
$\int\FF=\F$ (for instance for $\FF=\{\F\}^{\uparrow_{\mathbb{F}X}}$),
so that 
\[
\F\in\lm_{\beta}\FF=\lm_{\beta}\alpha[\int\FF]
\]
so that by continuity, 
\[
\ell(\F)\in\lm_{\xi}\ell[\alpha[\int\FF]]=\lm_{\xi}\adh^{\natural}_{\xi_{\ell}}\int\FF=\lm_{\xi}\adh^{\natural}_{\xi_{\ell}}\F.
\]

Hence $\xi$ is $\ell$-selectively regular.
\end{proof}

Note that:
\begin{example}[$(\mathbb{F}_{\xi}X,\alpha_{\xi})$ need not be selectively regular,
even for a finite topological space $(X,\xi)$]

Let $X=\{0,1,2\}$ with the topology $\O_{\xi}=\{\emptyset,\{0\},\{0,2\},\{0,1,2\}\}$.
Every filter converges to $1$ because $\N_{\xi}(1)=\{X\}$ and thus
\[
\mathbb{F}_{\xi}X=\mathbb{F}X=\{\{0\}^{\uparrow},\{1\}^{\uparrow},\{2\}^{\uparrow},\{0,1\}^{\uparrow},\{0,2\}^{\uparrow},\{1,2\}^{\uparrow},\{0,1,2\}^{\uparrow}\}.
\]

Consider $\mathbb{A}=\{\{0\}^{\uparrow},\{2\}^{\uparrow}\}\subset\mathbb{F}_{\xi}X$,
$\FF=\{\mathbb{A}\}^{\uparrow}\in\mathbb{FF}_{\xi}X$, and $\H=\{1,2\}^{\uparrow}\in\mathbb{F}_{\xi}X$.
Since 
\[
\int\FF=\{0\}^{\uparrow}\cap\{2\}^{\uparrow}=\{0,2\}^{\uparrow},
\]
$\lim_{\xi}\int\FF=\{1,2\}\in\H$ and thus $\H\in\lm_{\alpha_{\xi}}\FF$.
Consider the centered limit-selection $\ell:\mathbb{F}_{\alpha_{\xi}}(\mathbb{F}_{\xi}X)\to\mathbb{F}_{\xi}X$
given by $\ell(\{\G\}^{\uparrow})=\G$ if $\G\in\mathbb{F}_{\xi}X$,
$\ell(\FF)=\H$ and $\ell$ is arbitrary for every other $\UU\in\mathbb{F}_{\alpha_{\xi}}(\mathbb{F}_{\xi}X)$,
that is, $\ell(\UU)\in\lm_{\alpha_{\xi}}\UU$ is all we know. Note
that 
\[
\alpha(\mathbb{A})\cap\mathbb{F}_{\alpha_{\xi}}(\mathbb{F}_{\xi}X)=\{\FF,\{\{0\}^{\uparrow}\}^{\uparrow},\{\{2\}^{\uparrow}\}^{\uparrow}\}
\]
 and thus 
\[
\adh_{(\alpha_{\xi})_{\ell}}\mathbb{A}=\ell(\alpha(\mathbb{A})\cap\mathbb{F}_{\alpha_{\xi}}(\mathbb{F}_{\xi}X))=\{\H,\{0\}^{\uparrow},\{2\}^{\uparrow}\},
\]
and $\GG=\adh^{\natural}_{(\alpha_{\xi})_{\ell}}\FF=\{\H,\{0\}^{\uparrow},\{2\}^{\uparrow}\}^{\uparrow}$,
so that
\[
\int\GG=\{1,2\}^{\uparrow}\cap\{0\}^{\uparrow}\cap\{2\}^{\uparrow}=\{X\}.
\]
Hence $\H\notin\lm_{\beta}\GG$ because $\H\nleq\int\GG$ and $\H\notin\alpha(\lm_{\xi}\int\GG)=\alpha(\{1\})$,
that is, 
\[
\ell(\FF)=\H\notin\lm_{\alpha_{\xi}}\adh^{\natural}_{(\alpha_{\xi})_{\ell}}\FF
\]
 and $(\mathbb{F}_{\xi}X,\alpha_{\xi})$ is not $\ell$-selectively
regular.
\end{example}

\begin{cor}
Let $(X,\xi)$ be a f-reciprocal convergence space with closed limits
and let $\ell$ be a centered limit-selection. The following are equivalent:
\begin{enumerate}
\item $\xi$ is $\ell$-selectively regular;
\item $\xi$ is $\xi_{\ell}$-regular;
\item $\ell:(\mathbb{F}_{\xi}X,\hat{\xi})\to(X,\xi)$ is continuous;
\item $\ell:(\mathbb{F}_{\xi}X,\alpha_{\xi})\to(X,\xi)$ is a retraction;
\item $\ell:(\mathbb{F}_{\xi}X,\alpha_{\xi})\to(X,\xi)$ is continuous;
\item $\ell:(\mathbb{F}_{\xi}X,\beta)\to(X,\xi)$ is continuous.
\end{enumerate}
\end{cor}

\begin{proof}
$(1)\iff(2)$: By f-reciprocity, $\ell(\F)\in\lim_{\xi}\F\cap\lim_{\xi}\adh^{\natural}_{\xi_{\ell}}\F$
implies $\lim_{\xi}\F=\lim_{\xi}\adh^{\natural}_{\xi_{\ell}}\F$,
and $(4)\iff(5)$ because $(X,\xi)$ is a subspace of $(\mathbb{F}_{\xi}X,\alpha_{\xi})$
by Theorem \ref{thm:Xsubspaceoffilterspace}, and $\ell$ is centered.

$(1)\then(3)$: Let $\H\in\lim_{\hat{\xi}}\FF$, that is, $\lim_{\xi}\H\cap\lim_{\xi}\int\FF\neq\emptyset$,
so $\lim_{\xi}\H=\lim_{\xi}\int\FF$ by f-reciprocity. As $\xi$ is
$\ell$-selectively regular, Lemma \ref{lem:lofFrefines} yields
\[
\ell(\int\FF)\in\lm_{\xi}\adh^{\natural}_{\xi_{\ell}}\int\FF\subset\lm_{\xi}\ell[\FF].
\]
As $\ell(\int\FF)\in\lm_{\xi}\int\FF=\lim_{\xi}\H$, f-reciprocity
gives $\lim_{\xi}\H=\lim_{\xi}\ell[\FF]$ and thus $\ell(\H)\in\lm_{\xi}\ell[\FF]$.
Hence, $\ell:(\mathbb{F}_{\xi}X,\hat{\xi})\to(X,\xi)$ is continuous.

$(3)\then(5)$ because $\alpha_{\xi}\geq\hat{\xi}$ on $\mathbb{F}_{\xi}X$
when limits are closed, by Proposition \ref{prop:comparexihat} and
$(5)\then(6)$ because $\beta\geq\alpha_{\xi}$ on $\mathbb{F}_{\xi}X$.
Finally, that $(6)\iff(1)$ is Theorem \ref{thm:betalimitselcont}.
\end{proof}

\bibliographystyle{plain}

\end{document}